\documentclass[11pt,a4paper]{article}
\usepackage[margin=25mm]{geometry}
\usepackage[T1]{fontenc}
\usepackage{lmodern}
\usepackage{amsmath,amssymb,amsthm,booktabs,array,xcolor}
\usepackage{tikz}
\usetikzlibrary{positioning,arrows.meta}
\definecolor{ink}{RGB}{19,67,102}
\definecolor{soft}{RGB}{236,242,247}
\usepackage[colorlinks=true,linkcolor=ink,citecolor=ink,urlcolor=ink,
  pdftitle={Legitimate six-colorings of large projective planes and the Alon-F\"uredi conjecture},
  pdfauthor={Peter Sziklai},bookmarksnumbered=true]{hyperref}
\newcommand{\E}{\mathbb E}
\newcommand{\Prb}{\mathbb P}
\newcommand{\R}{\mathbb R}
\newcommand{\Z}{\mathbb Z}
\newcommand{\one}{\mathbf 1}
\newcommand{\tr}{\mathsf T}
\newcommand{\cA}{\mathcal A}
\newcommand{\cC}{\mathcal C}
\newcommand{\cD}{\mathcal D}
\newcommand{\cE}{\mathcal E}
\newcommand{\cI}{\mathcal I}
\newcommand{\cJ}{\mathcal J}
\newcommand{\cM}{\mathcal M}
\newcommand{\cO}{\mathcal O}
\newcommand{\cP}{\mathcal P}
\newcommand{\cR}{\mathcal R}
\newcommand{\cU}{\mathcal U}
\newcommand{\cV}{\mathcal V}
\newcommand{\cY}{\mathcal Y}
\newcommand{\leg}{\chi_{\mathrm{leg}}}
\newcommand{\Span}{\operatorname{span}}
\newcommand{\Cov}{\operatorname{Cov}}
\newcommand{\sgn}{\operatorname{sgn}}
\newcommand{\ii}{\mathrm i}
\newtheorem{theorem}{Theorem}[section]
\newtheorem{proposition}[theorem]{Proposition}
\newtheorem{lemma}[theorem]{Lemma}
\newtheorem{corollary}[theorem]{Corollary}
\numberwithin{equation}{section}
\title{\bfseries Legitimate six-colorings of large projective planes and the Alon-F\"uredi conjecture}
\author{Peter Sziklai}
\date{}
\begin{document}
\maketitle
\vspace{-2.5em}
\begin{abstract}
A point coloring of a projective plane is legitimate if the numbers of
points of the different colors on a line determine the line. We prove
that every projective plane of order $q\ge10^{50}$ admits a legitimate
six-coloring in which every line contains at least $q/100$ points of each
color. There are at least $2^{1.858(q^2+q+1)}$ such colorings with
labelled colors. Together with a lower bound of Alon and F\"uredi, the
least number of colors is five or six for these orders. This proves the upper half of their conjecture in a stronger form. We use probabilistic methods and the Combinatorial Nullstellensatz.
\end{abstract}

\section{Introduction}\label{intro}
Let $\Pi$ be a projective plane of order $q$ and put $N=q^2+q+1$. We
number its lines $\ell_1,\ldots,\ell_N$. For a coloring of the points
with classes $\cC_0,\ldots,\cC_{r-1}$ the \emph{profile} of a line
$\ell_i$ is the vector $(|\ell_i\cap\cC_0|,\ldots,|\ell_i\cap\cC_{r-1}|)$.
The coloring is \emph{legitimate} if distinct lines have distinct
profiles. Let $\leg(\Pi)$ be the least number of colors of a legitimate
coloring.

The problem of determining $\leg(\Pi)$ was raised by Rosa. Alon and
F\"uredi~\cite{AF} proved that $5\le\leg(\Pi)\le8$ for every plane of
sufficiently large order, and conjectured~\cite[Conjecture~4.1]{AF} that
$6\le\leg(\Pi)\le7$ in the same asymptotic sense. Bissacot and
Doin~\cite[Section~3]{BD} showed by the entropy compression method that
eight colors suffice for $q\ge10^{54}$ and that $42$ colors suffice for
every order. Nagy and Weiner~\cite{NW} studied the related question of how
often a single entry of the profile must repeat.

In the companion paper~\cite{comp56} the author obtains the following results.
\begin{itemize}
\item For Desarguesian planes of order $q=p^h$, the author gives a
three-page elementary proof, obtained without the use of computers or AI,
that $\leg(\mathrm{PG}(2,p^h))\in\{5,6\}$ if $h\ge21$ for $p=2$,
$h\ge14$ for $p=3$, or $h\ge9$ for $p\ge5$. The same proof and bounds
apply to all translation planes~\cite[Theorem~2]{comp56}.
\item We have $\leg(\mathrm{PG}(2,p^h))=5$ if $p=2$ and $h\ge2400$,
$p=3$ and $h\ge1200$, $p=5$ and $h\ge500$, or $p=7$ and $h\ge784$.
The same conclusion holds for every prime $11\le p\le43$ when $h$ is
odd and $h\ge16p^2$~\cite[Theorem~1]{comp56}. These infinite families disprove the lower
half of the Alon-F\"uredi conjecture.
\item For $q=2,3,4,5$ we have $\leg(\mathrm{PG}(2,q))=4$, and for every
prime power $7\le q\le53$ we have $\leg(\mathrm{PG}(2,q))=5$~\cite[Theorem~3]{comp56}. For $q\le49$ an optimal coloring can be
chosen with class sizes differing by at most one.
\end{itemize}
No projective plane $\Pi$ with $\leg(\Pi)=6$ is known. One may therefore
conjecture that $\leg(\mathrm{PG}(2,q))=5$ for every prime power $q>5$.

\begin{theorem}\label{main}
Every projective plane of order $q\ge10^{50}$ admits a legitimate
six-coloring in which every line contains at least $q/100$ points of each
color. In fact there are at least $2^{1.858N}$ such colorings with
labelled colors.
\end{theorem}

\begin{corollary}\label{fiveorsix}
If $q\ge10^{50}$, then $\leg(\Pi)\in\{5,6\}$.
\end{corollary}

The upper bound in Corollary~\ref{fiveorsix} is Theorem~\ref{main}. The
lower bound is due to Alon and F\"uredi~\cite[Theorem~3.1]{AF}; we recall
the short argument in Section~\ref{identity}. Thus the upper half of their
conjecture holds in the stronger form $\leg(\Pi)\le6$. For a given
plane the remaining question is whether five colors suffice. The order
in our theorem is an explicit sufficient bound. We discuss the estimates
that govern it in Section~\ref{remarks}.

\subsection{The incidence identity}\label{identity}
Let $A$ be the line-by-point incidence matrix. The axioms of a projective
plane give $A^\tr A=AA^\tr=qI+J$, where $J$ is the all-one matrix. Hence,
for scalar or vector weights $w_P$ on the points with mean $\bar w$,
\begin{equation}\label{variance}
 \sum_i\Big|\sum_{P\in\ell_i}(w_P-\bar w)\Big|^2=q\sum_P|w_P-\bar w|^2 ,
\end{equation}
since $J$ kills the centred weights. The same identity holds with points
and lines interchanged.

\begin{proof}[Proof of the lower bound in Corollary~\ref{fiveorsix}]
Take a coloring with at most four colors, allowing empty classes, so that
every line has four counts and the last is determined by the other three.
For one color let $w_P$ be its indicator. The right side
of~\eqref{variance} is at most $qN/4$, so at most $N/16$ lines have a count
of this color differing from the mean by more than $2\sqrt q$. Hence at
least $13N/16$ lines have their first three counts in fixed intervals of
length $4\sqrt q$, and these lines realise at most
$(4\sqrt q+1)^3<13N/16$ profiles.
\end{proof}

\subsection{Outline of the proof}\label{outline}
\paragraph{Splitting a color class.}
We start from a five-coloring with classes $\cC_0,\ldots,\cC_4$. Group the
lines by their profiles. Two distinct lines of the same group are
\emph{matched}, and an unordered matched pair is a \emph{collision}; the
number of collisions is $B=\sum_G\binom{|G|}2$. A set $\cR\subseteq\cC_0$
of \emph{reserved} points will provide the lower counts in
Theorem~\ref{main}. Put $S=\cC_0\setminus\cR$. We shall split
$\cC_0$ into colors $0$ and $5$. At each $P\in S$ introduce a variable
$x_P$ to which we intend to give value $0$ or $1$, with $1$ meaning a
change to color $5$. Write
\[
 y_i=\sum_{P\in S\cap\ell_i}x_P,\qquad
 \widetilde y_i=y_i+\sum_{P\in\cR\cap\ell_i}b_P ,
\]
where the $b_P$ are prescribed bits on the reserved points.
Thus $\widetilde y_i$ counts all points of color $5$ on $\ell_i$.
Merging colors $0$ and $5$ recovers the original profiles, so lines
from different groups remain distinguished. Within a group we need only
make the $\widetilde y_i$ distinct. Form the homogeneous product
\begin{equation}\label{prod}
 F=\prod_G\ \prod_{\ell_i,\ell_j\in G,\ i<j}(y_i-y_j)
\end{equation}
of degree $B$ in the $x_P$. Replacing $y_i$ by $\widetilde y_i$ gives
a polynomial $\widetilde F$ whose degree-$B$ part is $F$.

Suppose a squarefree monomial $x_{T_*}=\prod_{P\in T_*}x_P$ of degree $B$
has nonzero coefficient in $F$. Here squarefree means that no variable
$x_P$ occurs twice. After any choice of bits on $S\setminus T_*$ this
coefficient is unchanged in $\widetilde F$. Taking the difference between
the values at $1$ and $0$ in each variable of $T_*$ extracts it, since
every other monomial omits at least one of these variables. Some choice
on $T_*$ therefore makes $\widetilde F\ne0$. This is the zero-one case of
the Combinatorial Nullstellensatz~\cite{Alon}.

\paragraph{Finding the monomial.}
Such a monomial can exist only if $B\le|S|$. Our argument uses
$B<0.4713|S|$, leaving a margin below $|S|/2$. This half arises from
the Boolean lattice. In the algebra in which
every $x_P^2$ vanishes, multiplication by a sum of $n$ variables is
injective in degrees below $n/2$. This allows us to restore a missing factor
$y_i-y_j$ when a surviving monomial uses few points of $\ell_i$ and
$\ell_j$ (Lemma~\ref{restore}). The difficulty is that every point lies on
$q+1$ lines. We use incidence vectors restricted to sets of lines, together
with the fact that adding the same constant to all $y_i$ of one group
leaves $F$ unchanged. Section~\ref{free} shows that with high probability
these vectors span the relevant spaces, simultaneously for all sets of
lines that may be chosen after the coloring (Lemma~\ref{span}).
Section~\ref{split} turns this into the monomial
(Proposition~\ref{splitprop}).

\begin{figure}[htbp]
\centering
\begin{tikzpicture}[
  font=\small,
  box/.style={draw=ink, rounded corners=2pt, fill=soft, align=center,
              inner sep=4pt, line width=0.5pt},
  wide/.style={box, text width=14.2cm},
  narrow/.style={box, text width=4.45cm, minimum height=2.5cm},
  arr/.style={-{Stealth[length=2.2mm]}, ink, line width=0.6pt}]
\node[wide] (rule) {\textbf{\S\ref{rule} The random five-coloring}\\[1pt]
  first stage: free points ($a=\tfrac14$), uniform labels, core, reserve
  $\tfrac1{16}$ of the zeros;\\ cubic requests $W_{hP}$, scores $W_P$;
  second stage with redraw (Lemma~\ref{regression},
  Table~\ref{derivtable})};
\node[narrow, below=9mm of rule] (gauss)
  {\textbf{\S\ref{gauss} Two random lines}\\[2pt]
  Prop.~\ref{cf}: the difference $\Delta c$\\ of the color vectors is
  close\\ to $Z-\widehat Z$ in characteristic\\ function, for $|t|\le50$};
\node[narrow, left=4.5mm of gauss] (free)
  {\textbf{\S\ref{free} Free points}\\[2pt]
  L.~\ref{atom}: local bound $760/n^2$\\ (uses only the redraw floors)\\
  L.~\ref{groups}: groups have fewer than $m$ lines\\
  L.~\ref{span}: spanning (encoding)};
\node[narrow, right=4.5mm of gauss] (unions)
  {\textbf{\S\ref{sec:unions} Unions of lines}\\[2pt]
  L.~\ref{spread}: $|S\cap\cU|\approx\sigma|\cU|$\\ for all unions $\cU$ of
  $\le q$ lines\\ (one-point estimate of \S\ref{bridge});\\
  first-stage counts; (H3)};
\node[narrow, below=8mm of gauss, minimum height=0pt] (count)
  {\textbf{\S\ref{collisions} Collisions}\\[2pt]
  L.~\ref{fourier} and the series~\eqref{series}:\\ $\E B<0.44886\,sN$;
  Markov:\\ $\Prb(B<0.449\,sN)>3.1\cdot10^{-4}$};
\node[wide, below=8mm of count] (fix)
  {\textbf{\S\ref{sec:choose} Good outcomes} satisfy (H1)--(H3) and the
  conclusion of Lemma~\ref{span}.\\
  Counting the fresh uniform labels gives at least $3\cdot10^{-4}\,2^{1.6226N}$
  distinct five-colorings.};
\node[wide, below=7mm of fix] (split)
  {\textbf{\S\ref{split} Proposition~\ref{splitprop}}: a squarefree
  monomial $x_{T_*}$ with $|T_*|=B$ survives in $F$\\[1pt]
  tools: Lemma~\ref{restore} (restoring a matching, Boolean lattice),
  Lemma~\ref{bases} (several bases),\\ stability of $(H,Y)$ via the
  incidence identity~\eqref{variance}};
\node[wide, below=7mm of split] (main)
  {\textbf{\S\ref{outline} Combinatorial Nullstellensatz} on $\{0,1\}$
   gives at least $2^{0.236N}$ extensions per five-coloring.\\
   Merging colors $0$ and $5$ recovers the five-coloring. This proves
   \textbf{Theorem~\ref{main}}.\\
   At least $2^{1.858N}$ legitimate six-colorings have at least $q/100$ points of each color on every line.};
\draw[arr] (rule.south -| free.north) -- (free.north);
\draw[arr] (rule.south -| gauss.north) -- (gauss.north);
\draw[arr] (rule.south -| unions.north) -- (unions.north);
\draw[arr] (gauss.east) -- (unions.west);
\draw[arr] (gauss.south) -- (count.north);
\draw[arr] (free.south) -- (free.south |- fix.north);
\draw[arr] (count.south) -- (fix.north);
\draw[arr] (unions.south) -- (unions.south |- fix.north);
\draw[arr] (fix.south) -- (split.north);
\draw[arr] (split.south) -- (main.north);
\end{tikzpicture}
\caption{Structure of the proof. Arrows mean ``is used in''. The incidence
identity~\eqref{variance} is used in \S\S\ref{identity}--\ref{outline},
\S\ref{sec:proofsplit} and \S\ref{replacement}.}
\label{fig:structure}
\end{figure}
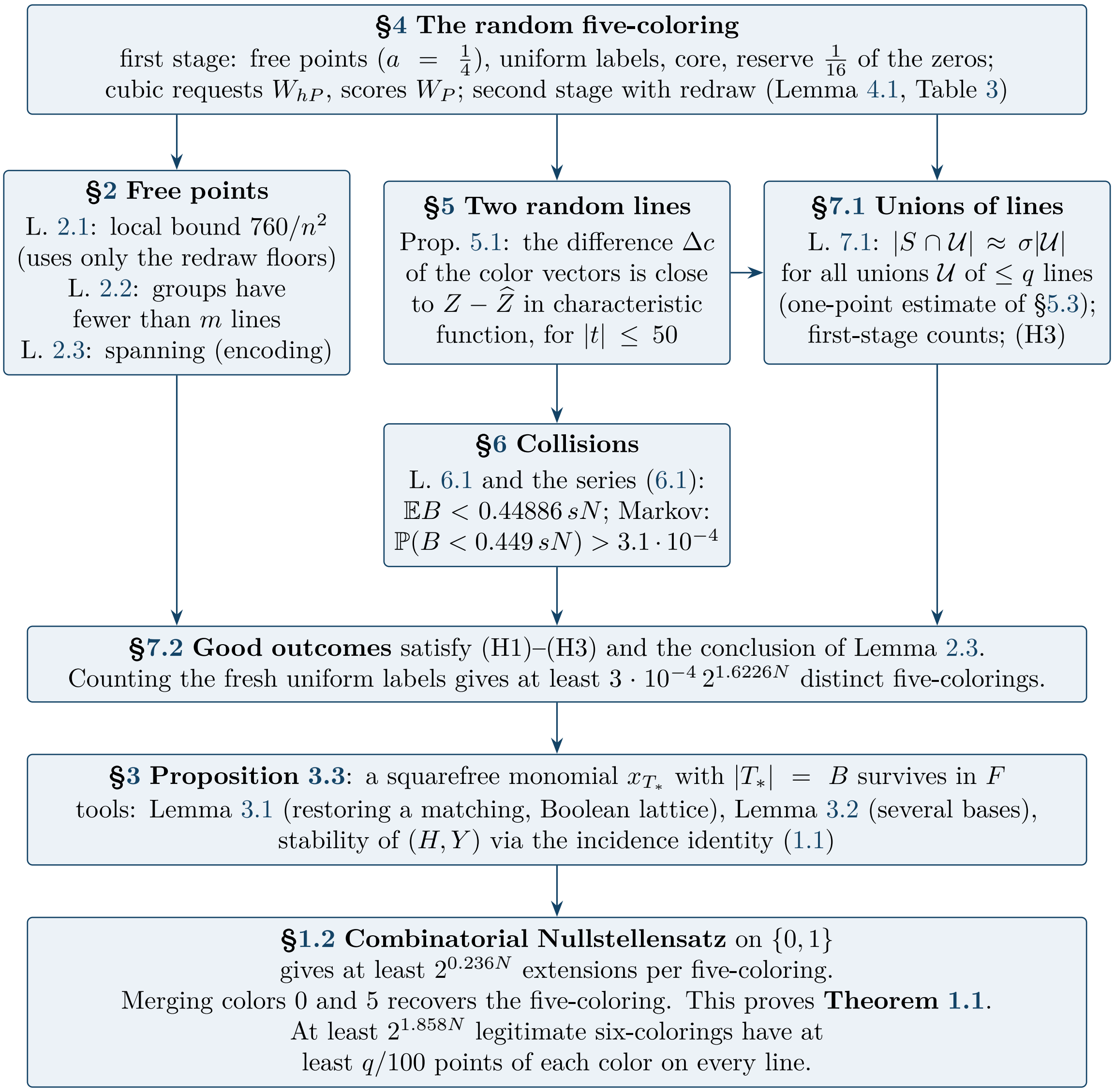

\paragraph{Few collisions.}
Put $s=3/7$. We aim for proportion $s$ of color $0$ and $1/7$ of each other
color. For independent colors the limiting value of $\E B/(sN)$
is about $0.553$, too large for the splitting argument. We leave a
quarter of the points free and color the
others at random. Each line then requests a correction depending on its
counts, through the cubic
\begin{equation}\label{cubic}
 g(w)=\frac{(6-|w|^2)\,w}{\sqrt{12}}
\end{equation}
in suitable coordinates, and each free point combines the requests of its
$q+1$ lines. The correction points outwards when $|w|^2<6$ and
inwards when $|w|^2>6$. By~\eqref{variance} the second moments of the
profiles are essentially forced, but their distribution changes shape, and
Sections~\ref{rule}--\ref{collisions} show that $\E B/(sN)<0.44886$. The key
step averages over the two lines being compared. After a Gaussian
approximation, the $q^2$ lines joining their points away from their
intersection carry independent random vectors. We reserve one sixteenth of the
initial zeros, which leaves about $61sN/64$ points in $S$. Since
$0.4713\cdot61/64>0.449$, there is room to require $B<0.449sN$ together
with the other conditions; Section~\ref{finish} completes the proof.
Figure~\ref{fig:structure} shows how the parts depend on each other.

\subsection{Conventions}\label{conventions}
All logarithms are natural, and $L=\lceil\log q\rceil$. From now on we
assume $q\ge10^{50}$, so $\log q>115$ and $L\ge116$. For uniform
numerical bounds we replace $L$ in increasing expressions by $1+\log q$
\emph{before} evaluating the resulting upper bounds at $q=10^{50}$.
Indeed, for nonnegative $u,v$ and $\alpha>0$,
\begin{equation}\label{monotone}
 (\log q)^u(1+\log q)^v/q^\alpha
 \quad\text{decreases when}\quad \log q>(u+v)/\alpha ,
\end{equation}
by logarithmic differentiation. The details are in Appendix~\ref{verification}
and in the accompanying program \texttt{Six\_colours\_aX\_verify.py}.

A quantity attached to the line $\ell_i$ carries the index $i$, as in
$y_i$, $e_i$, $X_i$ or $\lambda_i$, and a sum over $i$ runs over all lines
unless it is restricted. Groups and the other sets of lines used below are
subsets of $\{\ell_1,\ldots,\ell_N\}$. For such a set $H$, the space
$\R^H$ has the coordinate vectors $e_i$, $\ell_i\in H$. The notation is
collected in Table~\ref{tab:notation}.

We write $\E$ and $\Prb$ for expectation and probability, $\langle \psi\rangle$
for the average of a function $\psi$ over the points, and
$\|X\|_p=(\E|X|^p)^{1/p}$, where $|\,\cdot\,|$ is Euclidean length for
vectors. This norm satisfies the triangle inequality for $p\ge1$.
A random vector $X$ is \emph{centred} if its mean is zero. Its covariance
matrix is $\E[(X-\E X)(X-\E X)^\tr]$, so that the variance of $v^\tr X$
is $v^\tr\Cov(X)v$. By a \emph{characteristic function} we mean the
average $\E e^{\ii t^\tr X}$ as a function of $t$, where $\ii^2=-1$.
Independence turns the characteristic function of a sum into a product.

For a nonnegative random variable $X$ and $u>0$,
Markov's inequality states $\Prb(X\ge u)\le\E X/u$. We use the bounded
differences inequality~\cite{McDiarmid}: if $X$ is a function of independent
trials and changing trial $k$ alone changes $X$ by at most $c_k$, then
\begin{equation}\label{bd}
 \Prb(X\ge\E X+u)\le\exp\Big(-2u^2\Big/\sum_kc_k^2\Big)
\end{equation}
for $u>0$, and the same bound holds for $\Prb(X\le\E X-u)$. To
\emph{expose} trials means to condition on their outcomes. The probability
that any of several conditions fails is at most the sum of their
failure probabilities (the \emph{union bound}).

\begin{table}[htbp]
\centering\small
\renewcommand{\arraystretch}{1.02}
\begin{tabular}{@{}>{\raggedright\arraybackslash}p{3.1cm}%
>{\raggedright\arraybackslash}p{9.9cm}l@{}}
\toprule
Symbol & Meaning & Where\\
\midrule
\multicolumn{3}{@{}l}{\emph{The plane and the splitting}}\\
$q$, $N$ & order of the plane; $N=q^2+q+1$ points and lines & \S\ref{intro}\\
$\ell_1,\ldots,\ell_N$ & the lines; a quantity attached to $\ell_i$ carries the index $i$ & \S\ref{conventions}\\
$A$, $J$ & incidence matrix, all-one matrix; $A^\tr A=AA^\tr=qI+J$ & \S\ref{identity}\\
$\cC_0,\ldots,\cC_4$ & color classes of the five-coloring & \S\ref{outline}\\
group, matched & lines with equal profile; two distinct lines of one group & \S\ref{outline}\\
collision, $B$ & unordered matched pair; $B=\sum_G\binom{|G|}2$ & \S\ref{outline}\\
$\cR$, $S$ & reserved points; $S=\cC_0\setminus\cR$ & \S\ref{outline}\\
core & unreserved initial zeros; a subset of $S$ & \S\ref{sec:firststage}\\
$x_P$, $y_i$, $\widetilde y_i$ & splitting variables; $y_i=\sum_{P\in S\cap\ell_i}x_P$; $\widetilde y_i$ adds the reserved bits & \S\ref{outline}\\
$F$, $\widetilde F$ & product of the comparisons $y_i-y_j$ over the collisions; the same with $\widetilde y_i$ & \eqref{prod}\\
$\cA$, survives & squarefree algebra; nonzero coefficient of $x_T$ & \S\ref{sec:monomials}\\
$L$, $m$ & $L=\lceil\log q\rceil$; group-size bound $m=360L$ & \S\ref{conventions}, L.~\ref{groups}\\[3pt]
\multicolumn{3}{@{}l}{\emph{The random five-coloring}}\\
$s$; $a,\gamma,\nu$ & target share $3/7$ of color $0$; $1/4$, $11/20$, $a-a^2\gamma^2$ & \S\ref{outline}; \S\ref{rule}\\
$V_0$, $v_j$ & four-dimensional subspace of $\R^7$; vector $\sqrt7P_0e_j$ of label $j$ & \S\ref{sec:firststage}\\
$\theta_P$, $\xi_P$ & indicator of a free point; scaled initial label vector & \S\ref{sec:firststage}\\
$g$, $W_{hP}$, $W_P$ & the cubic~\eqref{cubic}; request of the ray $\ell_h$ at $P$; score of $P$ & \S\ref{sec:firststage}\\
$\gamma_0$, $\beta$, $\varrho$ & response constant; input weight; $\beta/\sqrt{1-\beta^2}$ & \S\ref{sec:secondstage}\\
$f$, $K$, $b$ & conditional mean, covariance, probability of color $0$ & \S\ref{sec:secondstage}\\
$\varphi_r,\omega_r,\kappa_r$ & derivative bounds for $f,b,K$ & Table~\ref{derivtable}\\
$\sigma$ & $61s/64$, the limiting expected density of $S$ & \S\ref{sec:unions}\\[3pt]
\multicolumn{3}{@{}l}{\emph{Two random lines}}\\
$\ell_i,\ell_j$; $\Delta$ & target lines; $\Delta v=q^{-1/2}(\sum_{P\in \ell_i}v_P-\sum_{P\in \ell_j}v_P)$ & \S\ref{gauss}\\
$c_P$ & final label vector of $P$ & \S\ref{gauss}\\
$Z$, $\widehat Z$ & $\sqrt{1-a}\,G+a\gamma g(G)+\sqrt\nu G'$ and an independent copy & Prop.~\ref{cf}\\
$\cY$, $\cV$ & phase and Gaussian damping after the sampling noise & \eqref{YV}\\
$X_h$, $Y_h$, $G_{\mathrm c}$ & $q^{-1/2}\sum_{P\in\ell_h}\xi_P$; independent line vectors; common shift & \S\ref{bridge}\\
$A_{uv}$, $R_u$, $C_v$, $G_*$ & grid cells $g(Y_{uv})$; row and column vectors; common shift & \S\ref{grid}\\
$X$, $L_0$ & difference of the counts of colors $1,\ldots,4$ on $\ell_i,\ell_j$; columns $v_j-v_7$, so $\Delta c=L_0X/\sqrt q$ & \S\ref{collisions}\\
$\Sigma_7$, $\delta_Z$ & covariance of the color indicators of a uniform label; density of $Z-\widehat Z$ at $0$ & \S\ref{collisions}\\[3pt]
\multicolumn{3}{@{}l}{\emph{The splitting proposition}}\\
$\partial_i$, $\partial_v$, $D_P$ & line, directional and point derivatives & \S\ref{sec:monomials}\\
$v_H(P)$, $u_G$ & incidence column of $P$ on $H$; indicator vector of a group $G$ & \S\ref{sec:spanning}\\
$\cO$ & a set of excluded points & L.~\ref{span}\\
$d_\cE(P)$, private & number of members of $\cE$ through $P$; on no other member & \S\ref{sec:spanning}, \S\ref{sec:splitprop}\\
$\cI$, $G_0$, $T$, $T'$ & lines of a minimal vanishing set of groups; one of these groups; used points at the start and at the end & \S\ref{sec:proofsplit}\\
heavy, light & $G_0$ and the groups with a line where $|T\cap\ell_i|>0.499|S\cap\ell_i|$; groups disjoint from $H$ & \S\ref{sec:proofsplit}\\
$\cE$, $\cE_0$ & covered lines; those with at least $0.001q$ private core points & \S\ref{sec:proofsplit}\\
$H$, $Y$ & heavy groups and groups meeting $\cE$; points of $S\setminus T$ off the union of $\cE$ & \S\ref{sec:proofsplit}\\
$U$, $d$ & span of the $v_H(P)$, $P\in Y$; $d=|H\setminus\cE|-\dim U$ & \S\ref{sec:proofsplit}\\
$\cJ$ & a union of light groups & \S\ref{sec:proofsplit}\\
$Q$, $r$, $p_i$, block & complement of $U$; $\dim Q$; private core point of $\ell_i\in\cE_0$; points of one basis vector & \S\ref{sec:proofsplit}\\
$d_*,r_*,b_*,p_*,k_*$ & bookkeeping constants & \eqref{consts}\\
\bottomrule
\end{tabular}
\caption{Notation.}
\label{tab:notation}
\end{table}

\section{The random choices at the free points}\label{free}

\subsection{The conditional model}\label{sec:model}
In this section a \emph{first stage} has been carried out: some points have
received colors, the others are \emph{free}, and a set of points of
color~$0$, the \emph{core}, has been specified. We assume
\begin{equation}\label{firststage}
 \text{every line contains at least $0.24q$ free points and at least $0.3q$
 core points.}
\end{equation}
The free points are then colored independently, with probabilities that
may depend on the point and on the first stage, such that at each free point
color $0$ has probability at least $3/140$ and each of the colors
$1,\ldots,4$ has probability at least $1/140$. All probabilities in this
section are conditional on the first stage. Groups and collisions refer to
the resulting five-coloring. The rule of Section~\ref{rule} has these
properties.

\begin{lemma}\label{atom}
Let $n\ge10^{10}$. Suppose that the counts of the colors $1,\ldots,4$ on a
line are a fixed vector plus the counts of $n$ independent free trials as
above. Then each value is taken with probability at most $760/n^2$.
\end{lemma}

\begin{proof}
A free trial contributes a random vector taking the values
$0,e_1,\ldots,e_4\in\Z^4$ with probabilities $p_0,\ldots,p_4$. For
$u\in[-\pi,\pi]^4$ put $z_0=1$, $z_j=e^{\ii u_j}$ and $z=\sum_jp_jz_j$, the
characteristic function of the trial at $u$. Let $\varepsilon_0=3/140$ and
$\varepsilon_j=1/140$ for $j\ge1$, so that $\sum_j\varepsilon_j=1/20$.
Since $|z_j|=1$ and $p_j\ge\varepsilon_j$,
\[
 1-|z|^2=\sum_jp_j|z_j-z|^2\ge\sum_j\varepsilon_j|z_j-z|^2
 \ge 20\sum_{j<k}\varepsilon_j\varepsilon_k|z_j-z_k|^2 ,
\]
where the last step is the weighted identity
$\min_w\sum_j\varepsilon_j|z_j-w|^2=\sum_{j<k}\varepsilon_j\varepsilon_k
|z_j-z_k|^2/\sum_j\varepsilon_j$. Keeping only the pairs $\{0,j\}$ we get
\[
 1-|z|^2\ge\frac{60}{19600}\sum_{j=1}^4|1-e^{\ii u_j}|^2
 =\frac{120}{19600}\sum_{j=1}^4(1-\cos u_j).
\]
For $|t|\le\pi$ we have $1-\cos t\ge2t^2/\pi^2$. This gives a bound
on the whole cube. Near zero we gain by keeping all pairs. Set
$u_0=0$, $\alpha=1-1/1200$ and $\Sigma_7=I/7-J/49$. If
$\max_j|u_j|\le1/20$, then $|u_j-u_k|\le1/10$, so Taylor's inequality
gives $2(1-\cos(u_j-u_k))\ge\alpha(u_j-u_k)^2$.
The variance of the numbers $u_j$ with probabilities $20\varepsilon_j$
is $u^\tr\Sigma_7u$. Thus $1-|z|^2\ge\alpha u^\tr\Sigma_7u/20$.
Using $|z|\le\exp(-(1-|z|^2)/2)$, we obtain
\begin{equation}\label{single}
 |z|\le e^{-c_1|u|^2}\quad(u\in[-\pi,\pi]^4),\qquad
 |z|\le e^{-\alpha u^\tr\Sigma_7u/40}\quad(\max_j|u_j|\le1/20),
\end{equation}
where $c_1=120/(19600\pi^2)>6.2\cdot10^{-4}$.

The probability that an integer vector $Y$ equals $y$ is the average of
$\E e^{\ii u^\tr(Y-y)}$ over the cube $[-\pi,\pi]^4$, since every nonzero
integer frequency integrates to zero. Characteristic functions of
independent summands multiply. On the inner cube $\max_j|u_j|\le1/20$ use
the second bound and extend its integral to $\R^4$. The eigenvalues of
$\Sigma_7$ are $1/7$ three times and $3/49$ once. Integrating in these four
directions using $\int_\R e^{-bt^2}dt=\sqrt{\pi/b}$, and using the first
bound outside the inner cube, gives
\[
 \Prb(Y=y)\le
 \frac{400}{4\pi^2\alpha^2\sqrt{\det\Sigma_7}\,n^2}
       +e^{-c_1n/400}<\frac{760}{n^2}.
 \qedhere
\]
\end{proof}

\begin{lemma}\label{groups}
Put $m=360L$. Except with probability at most $q^{-2}$, every group has
fewer than $m$ lines.
\end{lemma}

\begin{proof}
Fix $m$ lines and expose the colors of the points lying on at least two of
them. Each of the lines keeps at least $0.24q-m\ge q/4.2$ free points lying
on no other of them; as these sets are disjoint, the profiles become
independent. Given the profile of one line, Lemma~\ref{atom} shows that all
others have the same profile with probability at most $(a_1/q^2)^{m-1}$,
where $a_1=760\cdot4.2^2<13500$. Using $\binom Nm\le N^m/m!$,
$m!\ge(m/e)^m$ and $N\le1.0001q^2$, the expected number of sets of $m$ lines
with a common profile is at most
\[
 N\,\frac{(1.0001a_1)^{m-1}}{m!}\le N\Big(\frac{1.0001\,e\,a_1}m\Big)^m
 \le N\,0.9^m<q^{-2},
\]
since $m\ge41760$ and $0.9^m\le e^{-m/10}\le q^{-36}$.
\end{proof}

\subsection{Spanning on groups chosen after the coloring}\label{sec:spanning}
For a set $H$ of lines, a point $P$ and a group $G\subseteq H$ put
\[
 v_H(P)=\sum_{\ell_i\in H,\ P\in \ell_i}e_i,\qquad
 u_G=\sum_{\ell_i\in G}e_i .
\]
Thus $v_H(P)\in\R^H$ is the incidence column of $P$ restricted to $H$. For a
family $\cE$ of lines, $d_\cE(P)$ denotes the number of members of $\cE$
through~$P$.

\begin{lemma}\label{span}
Except with probability at most $q^{-2}$ the following holds for every
union $H$ of whole nonsingleton groups with $|H|\le2\cdot10^6q\log q$, every
$\cE\subseteq H$ with $|\cE|\le q$, and every set $\cO$ of at most
$q/10^5$ points: the vectors
\begin{equation}\label{generators}
 u_G\ \ (G\subseteq H\text{ a group}),\qquad
 v_H(P)\ \ (P\notin\cO\text{ a core point with }d_\cE(P)\le3000\log q)
\end{equation}
span $\R^H$.
\end{lemma}

We call a set of lines a \emph{list}, and pairs of lines are
\emph{disjoint} if no line occurs in two of them. A list that is fixed
before the free points are colored is unlikely to contain many disjoint
matched pairs (Step~1 below). If spanning fails, a vector orthogonal
to~\eqref{generators} leads to a list with many disjoint matched pairs which
can be reconstructed from a short description (Step~2), and there are few
descriptions (Step~3). This is an encoding argument in the spirit of the
entropy compression method~\cite{MT}, which Bissacot and Doin~\cite{BD}
applied to legitimate colorings.

\begin{proof}
\emph{Step 1: prescribed lists.} Let $\tau=\lfloor 0.07q\rfloor$ and
$n_1=2\cdot10^6q\log q$. We claim that for any collection of at most
$q^{q/36}$ lists of at most $n_1$ lines, fixed before the free points are
colored, the probability that some list contains $\tau$ disjoint matched
pairs is less than $q^{-2}$. Fix a list and $\tau$ disjoint pairs from it.
Expose the colors of the points lying on two of the $2\tau$ lines. Each
line keeps at least $0.24q-2\tau\ge q/10$ free points lying on no other of
them. Given one profile in each pair, Lemma~\ref{atom} bounds the
probability that every pair is matched by $(7.6\cdot10^4/q^2)^\tau$. A list
of at most $n_1$ lines contains at most $n_1^{2\tau}/\tau!$ choices of
$\tau$ disjoint pairs, and $\tau!\ge(\tau/e)^\tau$ with $\tau\ge q/14.3$.
So the probability for one list is at most
\[
 \Big(\frac{e\cdot7.6\cdot10^4\,n_1^2}{\tau q^2}\Big)^\tau
 \le\Big(\frac{5.9\cdot10^{19}(\log q)^2}q\Big)^\tau\le q^{-\tau/2}
 \le q^{-q/28.6},
\]
because $5.9\cdot10^{19}(\log q)^2\le \sqrt q$. Multiplying by $q^{q/36}$
proves the claim.

\emph{Step 2: a failure of spanning yields a list.} Suppose that spanning
fails for some $H,\cE,\cO$, and let $h=|H|$. Choose a nonzero
$\lambda\in\R^H$ orthogonal to all vectors in~\eqref{generators},
normalised so that $\sum_i|\lambda_i|=1$, and extend it by zero to all
lines.

First we locate the points of large $\cE$-degree without recording $\cE$.
Choose each member of $\cE$ independently with probability $1/150$, and
call a point \emph{marked} if it lies on at least $10\log q$ chosen lines.
For a point $P$ let $X$ be the number of chosen lines through $P$; its mean
is $\mu=d_\cE(P)/150$. If $d_\cE(P)>3000\log q$, then $\mu>20\log q$ and,
by Markov's inequality applied to $2^{-X}$ with $\E2^{-X}\le e^{-\mu/2}$,
\[
 \Prb(X<10\log q)\le2^{10\log q}e^{-\mu/2}\le q^{-10(1-\log2)}\le q^{-3}.
\]
If $d_\cE(P)\le300\log q$, then $\mu\le2\log q$, and Markov's inequality
applied to $e^X$ with $\E e^X\le e^{(e-1)\mu}$ gives
$\Prb(X\ge10\log q)\le q^{-10+2(e-1)}\le q^{-6}$. Summing over the at most
$1.0001q^2$ points, and using Markov's inequality for the number of chosen
lines, we find a choice of at most $q/75$ lines such that every point with
$d_\cE(P)>3000\log q$ is marked and no point with $d_\cE(P)\le300\log q$ is
marked. The random choices in this step only show that suitable data exist;
they need not be independent of the coloring.

Let $\cP$ be the set of core points that are neither in $\cO$ nor marked;
it is determined by the first stage, $\cO$ and the chosen lines. A marked
point lies on more than $300\log q$ members of $\cE$. The members of $\cE$
other than a given line $\ell_i$ meet $\ell_i$ in at most $|\cE|\le q$
points in total, so $\ell_i$ contains fewer than $q/(300\log q-1)$ marked
points. With~\eqref{firststage} this gives
$n_i=|\ell_i\cap\cP|\ge0.3q-q/10^5-q/(300\log q-1)\ge0.29q$ for every
line $\ell_i$. No point of $\cP$ has $\cE$-degree above $3000\log q$, so
$\lambda$ is orthogonal to $v_H(P)$ for all $P\in\cP$. Summing these
relations over $P\in \ell_i\cap\cP$ gives, for every line $\ell_i$,
\begin{equation}\label{lambdaid}
 n_i\lambda_i=-\sum_{\ell_j\in H,\ j\ne i}\lambda_j\,
 \one\{\ell_i\cap\ell_j\in\cP\},
\end{equation}
because each line $\ell_j\ne\ell_i$ meets $\ell_i$ in exactly one point; for
$\ell_i\notin H$ the left side is zero. In particular
$|\lambda_i|\le1/(0.29q)$.

Next we estimate all $\lambda_i$ without knowing $H$. Draw
$n_2=\lceil1.3\cdot10^4(h/q)^2\log q\rceil$ lines independently, choosing
the line $\ell_j$ with probability $|\lambda_j|$, and record each drawn line
with the sign of its coefficient. For a line $\ell_i$ and a drawn line
$\ell_j$ record the value $0$ if $j=i$ or $\ell_i\cap\ell_j\notin\cP$, and
$-\sgn(\lambda_j)$ otherwise. By~\eqref{lambdaid} this value has mean
$n_i\lambda_i$. By~\eqref{bd}, the average over the draws differs from
$n_i\lambda_i$ by more than $0.29q/(16h)$ with probability at most
$2\exp(-n_2(0.29q)^2/(512h^2))\le2q^{-2.13}$, and $2Nq^{-2.13}<1$. So
there are draws for which, after division by $n_i$, every $\lambda_i$ is
estimated within $1/(16h)$.

List the lines whose estimated coefficient has absolute value at least
$1/(8h)$. All of them lie in $H$, and every line $\ell_i$ with
$|\lambda_i|\ge1/(4h)$ is listed, so the unlisted lines carry total mass at
most $1/4$. Since $\lambda$ is orthogonal to every $u_G$, in each group the
positive and the negative coefficients have the same total mass, and summed
over the groups each of these masses is $1/2$. After the unlisted lines are
removed, the smaller of the two masses, summed over the groups, is still at
least $1/4$. Pairing listed lines of opposite signs inside each group, and
using $|\lambda_i|\le1/(0.29q)$, we obtain at least $0.29q/4>0.07q$
disjoint matched pairs in the list.

\emph{Step 3: counting descriptions.} The list was obtained from the first
stage and the following data: $h$; the set $\cO$; the chosen members of
$\cE$; and the $n_2$ drawn lines with their signs. Here
$n_2\le1+5.2\cdot10^{16}(\log q)^3\le q/10^5$. Padding each part to its
maximal length, the data fit into $1+q/10^5+q/75+q/10^5\le q/74$ slots, each
with at most $2N+1\le3q^2$ possible values. Since $(3q^2)^{q/74}\le
q^{q/36}$, there are at most $q^{q/36}$ descriptions. Decoding all of them,
and discarding invalid ones and lists with more than $n_1$ lines, gives a
collection of at most $q^{q/36}$ lists that depends only on the first
stage. This is why the construction of the lists uses only the core,
which is already known. We can apply Step~1 to the entire collection
without conditioning on the groups produced by the second stage.
Every failure of spanning produces a list in this collection with
$\tau$ disjoint matched pairs, which by Step~1 has probability less than
$q^{-2}$.
\end{proof}

\section{Splitting the zeros}\label{split}

In this section we fix a five-coloring, a set $S\subseteq\cC_0$, and a
subset of $S$ called the core. There is no randomness. Groups, collisions
and $B$ are as in Section~\ref{outline}.

\subsection{Monomials and derivatives}\label{sec:monomials}
Let $\cA=\R[x_P:P\in S]/(x_P^2:P\in S)$; the squarefree monomials
$x_T=\prod_{P\in T}x_P$, $T\subseteq S$, form a basis of $\cA$. A squarefree
monomial \emph{survives} in a polynomial if its coefficient is nonzero; this
is the same in $\cA$ and in the polynomial ring. A \emph{comparison} is a
linear form $y_i-y_j$, where as before $y_i=\sum_{P\in S\cap\ell_i}x_P$.

\begin{lemma}\label{restore}
Let $\Theta$ be a product of comparisons which vanishes in $\cA$. Remove
$\kappa$ of its factors forming a matching, that is, no line occurs in two
of them. Then no monomial $x_T$ surviving in the remaining product satisfies
\begin{equation}\label{room}
 |T\cap\ell_i|\le|S\cap\ell_i|/2-2\kappa-2\quad\text{for every line
 $\ell_i$ of the removed factors.}
\end{equation}
\end{lemma}

\begin{proof}
Suppose that $x_T$ survives and satisfies~\eqref{room}. We put the removed
factors back one at a time. After $k$ of them we keep a surviving monomial
$x_{T_k}$ with $|T_k\cap\ell_i|\le|T\cap\ell_i|+2k$ for every line $\ell_i$
of a factor not yet restored; $T_0=T$. Let $y_i-y_j$ be the next factor. It
involves only the variables of $\Omega=S\cap(\ell_i\triangle\ell_j)$, since
the common point of $\ell_i$ and $\ell_j$ cancels, and
$n=|\Omega|\ge|S\cap\ell_i|+|S\cap\ell_j|-2$. Write the current product as
$\sum_Mx_M\psi_M$, where $M$ runs over the subsets of $S\setminus\Omega$ and
$\psi_M$ lies in the subalgebra generated by the $x_P$ with $P\in\Omega$.
For $M=T_k\setminus\Omega$ the element $\psi_M$ is nonzero and homogeneous
of degree $|T_k\cap\Omega|$. Multiplication by $y_i-y_j$ acts on each
$\psi_M$ separately.

On $n$ variables, multiplication $\mu$ by the sum of the variables is
injective in each degree $e<n/2$. Indeed, give the squarefree monomials the
inner product in which they are orthonormal. The adjoint $\mu^*$ deletes a
variable in all possible ways, and counting terms gives
$\mu^*\mu-\mu\mu^*=(n-2e)\,\mathrm{id}$ in degree $e$: the terms exchanging
two variables cancel, and the diagonal coefficients are $n-e$ and $e$.
Hence $\|\mu\psi\|^2\ge(n-2e)\|\psi\|^2$. This is the one-step form of the
rank argument for the Boolean lattice~\cite{Gottlieb,Proctor}. Replacing
some variables by their negatives gives the same for multiplication by
$y_i-y_j$.

By~\eqref{room} and $k\le\kappa-1$,
\[
 |T_k\cap\Omega|\le|T_k\cap\ell_i|+|T_k\cap\ell_j|
 \le\frac{|S\cap\ell_i|+|S\cap\ell_j|}2-4\kappa-4+4k<\frac n2 .
\]
So $(y_i-y_j)\psi_{T_k\setminus\Omega}\ne0$, and a monomial $x_{T_{k+1}}$
with $T_{k+1}\setminus\Omega=T_k\setminus\Omega$ survives in the new
product. A line of a factor not yet restored differs from $\ell_i$ and
$\ell_j$ and meets $\Omega\subseteq\ell_i\cup\ell_j$ in at most two points,
which gives the induction step. After $\kappa$ steps a monomial survives in
$\Theta=0$, a contradiction.
\end{proof}

We find surviving monomials by differentiation in the ordinary polynomial
ring. For a set $\cI$ of lines consider polynomials in the variables $y_i$,
$\ell_i\in\cI$. Write $\partial_i=\partial/\partial y_i$ (a \emph{line
derivative}), $\partial_v=\sum_{\ell_i\in\cI}v_i\partial_i$ for
$v\in\R^\cI$, and, for $P\in S$,
\[
 D_P=\partial_{v_\cI(P)}=\sum_{\ell_i\in\cI,\ P\in\ell_i}\partial_i
\]
(a \emph{point derivative}). Vectors with fewer coordinates are extended by
zero. By the chain rule $D_P$ corresponds to $\partial/\partial x_P$ after
the substitution $y_i=\sum_{P\in S\cap\ell_i}x_P$. Hence, for a homogeneous
polynomial $\Theta(y)$ of degree $|T|$,
\begin{equation}\label{extract}
 \Big(\prod_{P\in T}D_P\Big)\Theta=\text{the coefficient of $x_T$ in
 $\Theta$ after the substitution.}
\end{equation}
All these operators commute. We use the following \emph{selection
principle}: if $\partial_{w_1}\cdots\partial_{w_k}\Theta\ne0$ and
$w_1=\sum_lc_lw'_l$, then $\partial_{w'_l}\partial_{w_2}\cdots\partial_{w_k}
\Theta\ne0$ for some $l$. We keep track of the form in which each factor is
written: a factor counts as a line derivative only if it is written as
$\partial_i$, and a point $P$ is \emph{used} while a factor $D_P$ is
present.

\subsection{Using several directions from one basis}\label{sec:bases}
We need to replace a list of coordinate derivatives by derivatives in
available directions. Each available direction has its own set of points
and can be used only once. The following observation bounds the number of
bases we need even when some coordinate derivatives repeat.

\begin{lemma}\label{bases}
Let $\Theta$ be a nonzero homogeneous real polynomial of degree $k$ in
$r\ge1$ coordinates, of degree at most $m-1$ in each one, where $m\ge2$.
Given $m+\lceil m\log r\rceil$ bases of $\R^r$, one can choose $k$
vectors from them whose successive directional derivatives of $\Theta$
give a nonzero constant. Each occurrence of a vector in the list of
bases may be used at most once.
\end{lemma}
\begin{proof}
Process one basis at a time. While some unused vector of that basis
gives a nonzero derivative of the current polynomial, take such a
derivative and mark the vector used. Directional derivatives do not
increase the degree in any coordinate. Suppose the degree drops from
$n$ to $n-l$ during this round. The resulting polynomial is constant
along the span of the $r-l$ unused vectors, since all its derivatives
in those directions vanish identically. Choose $l$ coordinate axes
complementary to that span. Restriction to their span preserves the
nonzero polynomial's degree by homogeneity, and every individual
degree is still at most $m-1$. Consequently
\[
 n-l\le l(m-1),\qquad n-l\le(1-1/m)n .
\]
After $\lceil m\log r\rceil$ rounds the degree is at most
$r(m-1)e^{-\lceil m\log r\rceil/m}\le m-1$. Each further basis reduces
any positive degree by at least one, proving the assertion.
\end{proof}

\subsection{The splitting proposition}\label{sec:splitprop}
Recall $m=360L$. The numbers $d_*,r_*$ bound dimensions, $b_*$ bounds
the number of points set aside for the bases, and $p_*,k_*$ bound the
numbers of derivative factors still to handle and of lines needed for
them. Put
\begin{equation}\label{consts}
\begin{gathered}
 d_*=(20000m)^2,\qquad r_*=d_*+10^4L,\qquad
 b_*=r_*mL(1+3000\log q),\\
 p_*=(1+m)(m^2+b_*),\qquad k_*=m\,p_* .
\end{gathered}
\end{equation}
For $q\ge10^{50}$ these numbers satisfy (Appendix~\ref{verification})
\begin{equation}\label{budget}
\begin{gathered}
 (d_*+1)k_*\le500mq,\qquad 7p_*+2\le0.0003q,\qquad
 b_*+p_*+m\le q/10^5,\\
 2000m\le2\cdot10^6\log q,\qquad r_*\le\sqrt q .
\end{gathered}
\end{equation}
A point on a member of a family of lines is \emph{private} if it lies on
no other member.

\begin{proposition}\label{splitprop}
Suppose that $S$ contains the core, every line contains at least $0.3q$
core points, $|S|\le0.41N$, and the conclusion of Lemma~\ref{span} holds.
Suppose also:
\begin{itemize}
\item[(H1)] $B<0.4713|S|$, and every group has fewer than $m$ lines;
\item[(H2)] every union $\cU$ of $\lceil0.99q\rceil$ lines satisfies
$|S\cap\cU|\ge0.4713|S|+0.0115N$;
\item[(H3)] in every family of fewer than $\lceil0.99q\rceil$ lines, all
but at most $10^4L$ members contain at least $0.001q$ private core points.
\end{itemize}
Then some squarefree monomial of degree $B$ has a nonzero coefficient in
the product $F$ of~\eqref{prod}.
\end{proposition}

\subsection{Proof of Proposition~\ref{splitprop}}\label{sec:proofsplit}
Suppose that $F$ vanishes in $\cA$. Choose a minimal set of nonsingleton
groups whose partial product vanishes in $\cA$. Let $\cI$ be the set of
their lines and, from now on, let $F$ denote their product. Fix one of these
groups, $G_0$. By minimality some $x_T$ survives in the product over the
other groups; $|T|\le B$. Choose a monomial in the $y_i$, $\ell_i\in G_0$,
with nonzero coefficient in the factor of $G_0$, and let $\Pi_0$ be the
product of the line derivatives given by its exponents; it has at most
$m^2$ factors. In the independent line variables, $\Pi_0$ differentiates
only the factor of $G_0$, turning it into the chosen coefficient times
the product of the factorials of its exponents. This scalar is nonzero.
Applying~\eqref{extract} to the remaining factors gives
\begin{equation}\label{start}
 \Big(\prod_{P\in T}D_P\Big)\Pi_0F\ne0 .
\end{equation}
We shall replace line derivatives by point derivatives at distinct points,
changing the set of used points only slightly, until at most one line
derivative is left in each group, and only in groups where~\eqref{room}
leaves room. Two facts make this possible. For every group $G\subseteq\cI$,
$\partial_{u_G}$ annihilates $F$ and all its derivatives, since each factor
of $F$ is invariant under adding a constant to the variables of one group.
And $F$ has degree $|G(i)|-1$ in $y_i$, where $G(i)$ is the group of
$\ell_i$, so a nonzero expression contains fewer than $m$ factors
$\partial_i$ for each line $\ell_i$.

\paragraph{Heavy groups.}
Call $G_0$ heavy, and also every group of $\cI$ containing a line $\ell_i$
with $|T\cap\ell_i|>0.499|S\cap\ell_i|$. Let $\rho=|T|/|S|$; by (H1),
$\rho<0.4713$. Applying~\eqref{variance} to the weights
$\one_T-\rho\one_S$, which have mean zero,
\[
 \sum_i\big(|T\cap\ell_i|-\rho|S\cap\ell_i|\big)^2=q|S|\rho(1-\rho)
 \le0.1025\,qN .
\]
A line as above contributes more than $(0.0277\cdot0.3q)^2$, since
$|S\cap\ell_i|\ge0.3q$. Hence there are fewer than $1485q$ heavy groups.

\paragraph{The covered lines.}
Build a family $\cE\subseteq\cI$: starting with $\cE=\varnothing$, adjoin
any line of $\cI\setminus\cE$ that contains fewer than $0.0115q$ points of
$S\setminus T$ outside the union of $\cE$. If $\cE$ reached
$\lceil0.99q\rceil$ lines, their union $\cU$ would contain fewer than
$0.0115q(0.99q+1)\le0.0115N$ points of $S\setminus T$; but (H2) and
$|T|\le B<0.4713|S|$ give $|(S\setminus T)\cap\cU|>0.0115N$. So
$|\cE|<\lceil0.99q\rceil$, and by (H3) all but at most $10^4L$ members of
$\cE$ have at least $0.001q$ private core points relative to $\cE$. Let
$\cE_0$ be the set of these members.

\paragraph{Unused points and stability.}
Let $H$ be the union of the heavy groups and of the groups meeting $\cE$.
Thus $\cE\subseteq H\subseteq\cI$ and $|H|\le(1485q+0.99q)m$. Let $Y$ be the
set of points of $S\setminus T$ outside the union of $\cE$; every line of
$\cI\setminus\cE$ contains at least $0.0115q$ points of $Y$. Put
\[
 U=\Span\{v_H(P):P\in Y\}\subseteq\R^{H\setminus\cE},\qquad
 d=|H\setminus\cE|-\dim U .
\]
We call $(H,Y)$ \emph{stable} if for every union $\cJ$ of whole groups of
$\cI$ disjoint from $H$ with $|\cJ|\le k_*$ and every $\cO\subseteq Y$ with
$|\cO|\le k_*$,
\begin{equation}\label{stable}
 \Span\{v_{H\cup\cJ}(P):P\in Y\setminus\cO\}=U\oplus\R^\cJ .
\end{equation}
The left side is always contained in the right side, since its projection
to $\R^H$ lies in $U$. If~\eqref{stable} fails for some $\cJ$ and $\cO$,
replace $H$ by $H\cup\cJ$ and $Y$ by $Y\setminus\cO$. The new span has
dimension at most $\dim U+|\cJ|-1$, so $d$ increases by at least one.

We claim that the pair is stable after at most $d_*$ replacements.
Consider any stage up to and including a possible $(d_*+1)$st
replacement. By~\eqref{budget} we have added at most $500mq$ lines
and removed at most $500mq$ points. Thus $|H|\le2000mq$.
Denote by $A'$ the set removed from $Y$ so far. The lines of
$\cI\setminus\cE$ previously had at least $0.0115q$ points in the original
$Y$. We allow a few lines to lose many of these points.

First apply~\eqref{variance} to $\one_{A'}$. The mean line count is
at most $500m\le0.0001q$. Hence the number of lines losing more than
$0.0005q$ points is at most
\[
 \frac{q|A'|}{(0.0004q)^2}\le4\cdot10^9m.
\]
Omit these rows temporarily. Every remaining row, indexed by a line
$\ell_i\in H\setminus\cE$, has $n_i=|\ell_i\cap Y|\ge0.011q$. Most have far
more. Counting incidences with the core gives $|S|\ge0.3qN/(q+1)\ge0.299N$,
so
\[
 |Y|\ge0.5287|S|-0.0115N-500mq\ge0.14N .
\]
Now~\eqref{variance} applied to $\one_Y$ shows that at most
$qN/(4(0.015q)^2)\le2000q$ lines have $n_i<q/8$.

Let $C$ be the incidence matrix of the remaining rows against $Y$, and let
$M$ be the matrix with entries $M_{ik}=|\ell_i\cap\ell_k\cap Y|/n_i$ for
$i\ne k$ and $M_{ii}=0$. As $CC^\tr$ has diagonal entries $n_i$ and
off-diagonal entries $|\ell_i\cap\ell_k\cap Y|$, every vector $x$ in the
kernel of $C^\tr$ satisfies $Mx=-x$. Thus the dimension of this kernel is at
most $\|M\|_{\mathrm F}^2$, the sum of the squares of the matrix entries.
Indeed, sum $|Mx|^2$ over an orthonormal basis of the kernel and extend it
to an orthonormal basis of the whole space. The off-diagonal entries in row
$i$ are $0$ or $1/n_i$. Restoring any omitted row increases the row
deficiency by at most one. It follows that
\[
 \begin{aligned}
 d&\le4\cdot10^9m+|H|\sum_i n_i^{-2}\\
  &\le4\cdot10^9m+2000m\big(128000m+2000/0.011^2\big)
       \le(20000m)^2=d_* ,
 \end{aligned}
\]
where the sum is over the retained rows.
As $d$ increases at each replacement, there are at most $d_*$ of them. From
now on $(H,Y)$ is stable. The groups of $\cI$ not contained in $H$ are
disjoint from $H$; we call them \emph{light}. Every line $\ell_i$ of a light
group satisfies $|T\cap\ell_i|\le0.499|S\cap\ell_i|$.

\paragraph{Supplying the missing directions.}
Extend a basis of $U$ by coordinate vectors $e_i$ with
$\ell_i\in H\setminus\cE_0$, and then by the coordinate vectors $e_i$ with
$\ell_i\in\cE_0$. This gives
\[
 \R^H=\R^{\cE_0}\oplus U\oplus Q,\qquad r=\dim Q=d+|\cE\setminus\cE_0|\le
 r_*,
\]
where $Q$ is spanned by $r$ coordinate vectors. If $r=0$ no preparation
is needed. Otherwise prepare $mL$ bases of $Q$. This many suffice in
Lemma~\ref{bases}, since $r\le r_*\le\sqrt q$ and
$m+\lceil m\log r\rceil\le mL$.

Each individual basis vector $w$ will have a representation
\begin{equation}\label{block}
 w=g-\sum_{\ell_i\in\cE_0}g_i\,v_H(p_i)-u,\qquad u\in U ,
\end{equation}
where $g$ is a generator from~\eqref{generators} and $p_i$ is a private
core point of $\ell_i$ relative to $\cE$. Call the set consisting of all
$p_i$ with $g_i\ne0$, together with $P$ if $g=v_H(P)$, the \emph{block}
of this occurrence of $w$. The representatives $p_i$ are included also
when $g=u_G$. We need all the blocks to be pairwise disjoint.

Construct the bases one vector at a time, putting in $\cO$ every point
in a previously allocated block, including those of the current basis.
For each $\ell_i\in\cE_0$ choose a private core point $p_i\notin\cO$.
The $\cE_0$ coordinates of $v_H(p_i)$ form the vector $e_i$. Hence
\[
 \pi(v)=v-\sum_{\ell_i\in\cE_0}v_i v_H(p_i)
\]
maps $\R^H$ onto $U\oplus Q=\R^{H\setminus\cE_0}$. Since
$|H|\le2000mq\le2\cdot10^6q\log q$, Lemma~\ref{span} implies that the $Q$
components of $\pi(g)$, for the allowed generators $g$, span $Q$. Select one
extending the partial basis. This gives~\eqref{block}, with a block
disjoint from $\cO$.

Indeed every allowed $g$ has at most $3000\log q$ nonzero coordinates
in $\cE_0$, by the degree bound for $v_H(P)$ and the size bound
$m\le3000\log q$ for a group. The total number of points allocated at
any stage is therefore at most $rmL(1+3000\log q)\le b_*\le q/10^5$.
This justifies both the invocation of Lemma~\ref{span} and the choice of
each $p_i$ from at least $0.001q$ private core points.

\paragraph{Replacing the derivatives.}
We modify~\eqref{start} in five steps, summarised in
Table~\ref{tab:steps}. Whenever a factor is written as a linear combination,
we keep one term by the selection principle.

\begin{table}[htbp]
\centering\small
\renewcommand{\arraystretch}{1.15}
\begin{tabular}{@{}p{0.4cm}>{\raggedright\arraybackslash}p{3.6cm}%
>{\raggedright\arraybackslash}p{4.8cm}>{\raggedright\arraybackslash}p{5cm}@{}}
\toprule
\# & Removes & Means & May create\\
\midrule
1 & point derivatives at used block points & $D_P=\sum_{\ell_i\ni P}\partial_i$ &
  line derivatives; afterwards at most $m^2+b_*$ of them\\
2 & line derivatives on $\cE_0$ & a batch of $m$ private core points of the
  line, then $\partial_i=D_P-\sum_{j\ne i,\,\ell_j\ni P}\partial_j$ & point
  derivatives in the batch, line derivatives off $\cE$; afterwards at most
  $p_*$ line derivatives\\
3 & line derivatives in $H\setminus\cE_0$ & split $e_i$ along $U\oplus Q$;
  the $Q$-parts together by Lemma~\ref{bases}, then~\eqref{block}
  and~\eqref{lift} & directions in $U$; point derivatives in blocks; line
  derivatives outside $H$\\
4 & directions in $U$ & \eqref{stable} with $\cJ=\varnothing$,
  then~\eqref{lift} & point derivatives at unused points of $Y$; line
  derivatives outside $H$\\
5 & a second line derivative in a light group & \eqref{stable} with $\cJ$
  the busy light groups, then~\eqref{lift} & a point derivative at an unused
  point of $Y$, or a line derivative in a light group that had none\\
\midrule
\multicolumn{4}{@{}p{14.8cm}@{}}{Steps 3--5 use at most $3p_*\le k_*$
points of $Y$, and the final set $T'$ of used points differs from $T$ in at
most $4p_*$ points. At most one line derivative is left in each light group;
expanding them removes a matching of comparisons, and Lemma~\ref{restore}
gives the contradiction.}\\
\bottomrule
\end{tabular}
\caption{The five replacement steps in the proof of
Proposition~\ref{splitprop}. All sums run over lines of $\cI$.}
\label{tab:steps}
\end{table}

\begin{enumerate}
\item For every used point $P$ in a block, write
$D_P=\sum_{\ell_i\in\cI,\,P\in\ell_i}\partial_i$ and keep one term.
Afterwards no block point is used, and there are at most $m^2+b_*$ line
derivatives.
\item Treat the lines of $\cE_0$ carrying line derivatives one at a time.
For such a line $\ell_i$ choose a \emph{batch} of $m$ private core points
of $\ell_i$ (relative to $\cE$) outside all blocks and earlier batches;
this is possible since $\ell_i$ has at least $0.001q$ private core points
and $b_*+p_*+m\le q/10^5$. Expand the point derivatives of the used points
of the batch as in step~1. As these points lie on no other line of $\cE$,
this creates no line derivative on $\cE$ other than $\partial_i$. Now fewer
than $m$ factors $\partial_i$ are present. Replace them one by one, using
distinct points $P$ of the batch, by
\[
 \partial_i=D_P-\sum_{\ell_j\in\cI,\ j\ne i,\ P\in\ell_j}\partial_j ,
\]
and keep one term. This removes every factor $\partial_i$ and creates no
line derivative on $\cE$. Each batch adds at most $m$ line derivatives, and
there are at most $m^2+b_*$ batches. So afterwards there are at most $p_*$
line derivatives, none of them on $\cE_0$, and blocks and batches together
contain at most $p_*$ points.
\item A remaining line derivative $\partial_i$ with $\ell_i\in H$ has
$\ell_i\notin\cE_0$, so $e_i\in U\oplus Q$. Write $e_i$ in a basis of $U$
together with the coordinate basis of $Q$, and keep one term for each
such derivative. Suppose this leaves $k$ coordinate derivatives in $Q$.
If $k=0$, proceed to step~4. Otherwise let $\Pi_1$ be the product of
\emph{all other} operators. Then $\Theta_Q=(\Pi_1F)|_Q$ is a nonzero
homogeneous polynomial of degree $k$ on $Q$, since those $k$ derivatives
give a nonzero constant. Here restriction sets all coordinates outside $Q$
to zero. The degree in each coordinate is at most $m-1$, as it was in $F$.

Apply Lemma~\ref{bases} to $\Theta_Q$. Replace the $k$ derivatives together
by the selected derivatives on $Q$. Their product on $\Pi_1F$ is nonzero
by the chain rule. Now expand each selected vector by~\eqref{block}
and keep one term. Group derivatives annihilate $F$ and its derivatives.
Thus we obtain a direction in $U$ or a factor $\partial_{v_H(P)}$
for a point $P$ of the corresponding block. All these points are
available, since the blocks are disjoint and were cleared in step~1.
For each such factor use
\begin{equation}\label{lift}
 \partial_{v_H(P)}=D_P-\sum_{\ell_j\in\cI\setminus H,\ P\in\ell_j}\partial_j
\end{equation}
and keep one term: a point derivative at an unused point, or a line
derivative outside $H$.
\item For each remaining direction $u\in U$ in turn apply~\eqref{stable}
with $\cJ=\varnothing$ and $\cO$ the set of used points of $Y$: then $u$ is
a combination of the vectors $v_H(P)$ with $P\in Y\setminus\cO$. Keep one
term and use~\eqref{lift}.
\item Now only point derivatives and line derivatives in light groups
remain. While some light group carries at least two line derivatives, let
$\cJ$ be the union of all light groups carrying line derivatives; then
$|\cJ|\le mp_*=k_*$. Take a factor $\partial_i$ in a group carrying at least
two. By~\eqref{stable}, $e_i$ is a combination of vectors
$v_{H\cup\cJ}(P)$ with unused $P\in Y$. Keep one term and use~\eqref{lift}
with $H\cup\cJ$ in place of $H$. The result is a point derivative or a line
derivative in a light group that carried none. In both cases
$\sum_G\max(0,n_G-1)$ decreases, where $n_G$ is the number of line
derivatives in $G$.
\end{enumerate}
Initially $Y$ is disjoint from $T$, and step~2 inserts points only on
members of $\cE$, hence outside $Y$. Steps 3--5 never increase the number
of factors that are not point derivatives, which is at most $p_*$ after
step~2, and each of these steps creates at most $p_*$ point derivatives.
So at most $3p_*\le k_*$ points of $Y$ are ever used, as required in
steps 4 and~5, and the final set $T'$ of used points differs from $T$ in
at most $4p_*$ points.

\paragraph{The contradiction.}
At the end there are $\kappa\le p_*$ line derivatives $\partial_{i_l}$, in
distinct light groups $G_l$. Since
$\partial_{i_l}F_{G_l}=\sum_{\ell_j\in G_l,\,j\ne i_l}F_{G_l}/
(y_{i_l}-y_j)$, where $F_{G_l}$ is the factor of $F$ belonging to $G_l$,
expanding the product gives lines $\ell_{j_l}\in G_l$ with
\[
 \Big(\prod_{P\in T'}D_P\Big)\frac F{\prod_l(y_{i_l}-y_{j_l})}\ne0 .
\]
By~\eqref{extract}, $x_{T'}$ survives in $F$ with the matching of the
comparisons $y_{i_l}-y_{j_l}$ removed. All these lines lie in light groups,
so
\[
 |T'\cap\ell_i|\le0.499|S\cap\ell_i|+4p_*\le|S\cap\ell_i|/2-2\kappa-2
\]
for each of them, because $|S\cap\ell_i|\ge0.3q$ and $7p_*+2\le0.0003q$.
This contradicts Lemma~\ref{restore}. \hfill$\square$

\section{The random five-coloring}\label{rule}
We fix
\[
 s=\tfrac37,\qquad a=\tfrac14,\qquad\gamma=\tfrac{11}{20},\qquad
 \nu=a-a^2\gamma^2 .
\]
Here $a$ is the probability that a point is left free, and $\gamma$
measures the response to a request.

\subsection{Coordinates, first stage and requests}\label{sec:firststage}
We use seven labels for the five colors. Labels $1,\ldots,4$ are the
colors $1,\ldots,4$, and labels $5,6,7$ all give color $0$. A uniform
label thus gives color $0$ with probability $s$. This device lets us
use a symmetric rule to obtain unequal color probabilities. Since the
five counts on a line have fixed sum, their deviations have four degrees
of freedom. We work in a four-dimensional space in which a uniform
label has identity covariance. Let
\[
 V_0=\{w\in\R^7:\textstyle\sum_jw_j=0,\ w_5=w_6=w_7\},
\]
a four-dimensional space with a fixed orthonormal basis, and let
$v_j=\sqrt7\,P_0e_j\in V_0$, where $P_0$ is the orthogonal projection onto
$V_0$. Then $|v_j|\le\sqrt6$ and $v_5=v_6=v_7$, so the vector of a label
determines its color. The vector of a uniform label has mean zero and
covariance $I$, because the all-one vector projects to zero and
$\sum_je_je_j^\tr=I$.

A standard Gaussian vector has independent coordinates, each with density
$e^{-x^2/2}/\sqrt{2\pi}$. The joint density depends only on distance from
the origin, so the same is true in every orthonormal basis. In particular
projections onto orthogonal subspaces are independent. We also use that
a centred jointly Gaussian family is determined by its covariances. Indeed,
every linear combination is a centred real Gaussian whose variance is
given by the covariance matrix, which determines the characteristic
function of the family.

\paragraph{First stage.}
Independently at every point $P$: with probability $a$ leave $P$ free and
put $\theta_P=1$; otherwise give $P$ a uniform label and put $\theta_P=0$.
Let $\xi_P=0$ if $P$ is free and $\xi_P=v_j/\sqrt{1-a}$ if $P$ has label
$j$. Then
\[
 \E\xi_P=0,\qquad\E\xi_P\xi_P^\tr=I,\qquad|\xi_P|\le\sqrt8,\qquad
 \theta_P\xi_P=0 .
\]
Independently, reserve each initial zero with probability $1/16$; the
unreserved initial zeros form the \emph{core}. Thus a point is free, a core point, a reserved point or
an initial point of a specified color $j\in\{1,\ldots,4\}$ with
respective probabilities
\[
 a=\tfrac14,\qquad
 \tfrac{15}{16}(1-a)s=\tfrac{135}{448},\qquad
 \tfrac1{16}(1-a)s=\tfrac9{448},\qquad\tfrac{1-a}7=\tfrac3{28}.
\]
The set $S$ will consist of the core and the free points that receive
color $0$; the reserved points form $\cR$.

\paragraph{Requests and scores.}
For a point $P$ and a line $\ell_h\ni P$ (a \emph{ray} with root $P$) put
\[
 W_{hP}=-\frac1{\sqrt{12}\,q^{3/2}}\sum_{R_1,R_2,R_3}
 \xi_{R_1}\big(\xi_{R_2}^\tr\xi_{R_3}\big),\qquad
 W_P=q^{-1/2}\sum_{\ell_h\ni P}W_{hP},
\]
where the sum runs over ordered triples of distinct points of
$\ell_h\setminus\{P\}$. Omitting the root makes $W_P$ independent of the
choices at $P$, and using distinct points makes $W_P$ affine in the vector
at any single point. If the $\xi_R$ were standard Gaussian vectors and
$w=q^{-1/2}\sum_{R\in \ell_h\setminus\{P\}}\xi_R$, then $W_{hP}$ would be the
part of $g(w)$ with three distinct indices, $g$ being the
cubic~\eqref{cubic}. The linear part of $g$ is cancelled, up to a small
error, by the terms with repeated indices (Section~\ref{bridge}). For a
standard Gaussian vector $G$ in $V_0$, the density of $|G|$ is proportional
to $t^3e^{-t^2/2}$ for $t>0$, by integration in polar coordinates. Thus
$|G|^2/2$ has density $xe^{-x}$ on $(0,\infty)$ and
$\E|G|^{2r}=2^r(r+1)!$. With rotational symmetry this shows that $g(G)$ is
centred with covariance $I$ and that $\E[g(G)G^\tr]=0$; for instance the
trace of the latter is $(6\E|G|^2-\E|G|^4)/\sqrt{12}=0$.

\subsection{Second stage}\label{sec:secondstage}
Let $Z_1,\ldots,Z_7$ be independent standard Gaussians and
\[
 \gamma_0=\frac{\sqrt7}6\,\E\max_jZ_j,\qquad
 \beta=\frac\gamma{(19/20)\gamma_0}.
\]
We show below that $\gamma_0>0.595$, hence $\beta<0.97303$.

At a free point with score $w\in V_0$ we form $\beta w+\sqrt{1-\beta^2}\,G'$
with a fresh standard Gaussian vector $G'$ in $V_0$, add independent
standard Gaussian noise in the orthogonal complement of $V_0$ in $\R^7$, and
choose the label of the largest of the seven coordinates (taking the
least index in case of a tie). Independently,
with probability $1/20$, we discard this label and choose a uniform label
instead (the \emph{redraw}). This is done independently at all free points,
with $w=W_P$. The redraw gives every label probability at least $1/140$,
so color $0$ has probability at least $3/140$ and the other colors at
least $1/140$, as required in Section~\ref{free}. Write $f(w)$, $K(w)$ and
$b(w)$ for the mean of the vector of the chosen label, its covariance
matrix, and the probability of color $0$, at input $w$.

\begin{table}[htbp]
\centering
\begin{tabular}{@{}lcccc@{}}
\toprule
 & $r=1$ & $r=2$ & $r=3$ & $r=4$\\
\midrule
$f$ & $9.9$ & $59$ & $430$ & $3700$\\
$b$ & $4.1$ & $24$ & $175$ & $1500$\\
$K$ & $73$ & $630$ & $6700$ & $82000$\\
\bottomrule
\end{tabular}
\caption{Bounds $\varphi_r$, $\omega_r$, $\kappa_r$ for the norms of the
derivatives of order $r$ of $f$, $b$ and $K$. The norm of a derivative of
order $r$ is its supremum on $r$ unit vectors; for matrices we use the
operator norm.}
\label{derivtable}
\end{table}

\begin{lemma}\label{regression}
For a standard Gaussian input $G$ the label is uniform, and
\[
 \E f(G)=0,\qquad\E[f(G)G^\tr]=\gamma I,\qquad
 \E K(G)+\E[f(G)f(G)^\tr]=I,\qquad\E b(G)=s .
\]
Moreover $|f|\le\sqrt6$, $\|K\|\le6$, $0\le b\le1$, and the derivatives of
orders $1$ to $4$ satisfy the bounds of Table~\ref{derivtable}.
\end{lemma}

\begin{proof}
At Gaussian input, before the redraw, the seven coordinates on which we
maximise form a standard Gaussian vector $Z$ in $\R^7$. By symmetry the
label is uniform, also after the redraw. This gives the first and the last
identity, and, by conditioning the second moment on $G$, the third. For the
maximising index $J_0$ the matrix $\E[e_{J_0}Z^\tr]$ has constant diagonal
and constant off-diagonal entries by symmetry. Its row sums vanish, since
the mean of the coordinates of $Z$ is independent of their differences and
hence of $J_0$. Its trace is $\E\max_jZ_j$. So it acts on the vectors with
coordinate sum zero as multiplication by $\E\max_jZ_j/6$, and with the
factor $\sqrt7$ in $v_j$ we get $\E[v_{J_0}Z_0^\tr]=\gamma_0I$, where $Z_0$
is the component of $Z$ in $V_0$. Moreover
$\E[G\mid\beta G+\sqrt{1-\beta^2}G']=\beta(\beta G+\sqrt{1-\beta^2}G')$, by
an orthogonal rotation of $(G,G')$, and the redraw contributes a factor
$19/20$. This gives $\E[f(G)G^\tr]=\frac{19}{20}\beta\gamma_0I=\gamma I$.

\emph{Bounding $\gamma_0$.} Write $\Phi$ for the standard normal
distribution function, $Y$ for a standard real Gaussian and
$d(y)=\Phi(y/\sqrt2)-1/2$. The maximum of the $Z_j$ has density
$7\Phi^6\Phi'$. Integrating $7x\Phi(x)^6\Phi'(x)$ by parts with
$x\Phi'(x)=-\Phi''(x)$ gives $\E\max_jZ_j=42\int\Phi'(x)^2\Phi(x)^5\,dx$.
Since $\Phi'(x)^2=e^{-x^2}/(2\pi)$, this equals
$21\,\E\,\Phi(Y/\sqrt2)^5/\sqrt\pi$. Expanding and using that $d(Y)$ is
symmetric,
\[
 \E\max_jZ_j=\frac{21}{\sqrt\pi}\Big(\frac1{32}+\frac54\E d(Y)^2+
 \frac52\E d(Y)^4\Big).
\]
Put $\Lambda(t)=\E d(\sqrt t\,Y)^2$. Writing $\Phi(\sqrt{t/2}\,Y)$ as the
probability that a standard normal variable lies below $\sqrt{t/2}\,Y$, one
sees that $\Lambda(t)+1/4$ is the probability that two standard normal
variables with correlation $t/(t+2)$ are both positive. Indeed, the
two variables can be realised as projections of a standard planar
Gaussian onto unit vectors making an angle $\arccos(t/(t+2))$.
The directions giving two positive projections occupy an angle
$\pi-\arccos(t/(t+2))$. Dividing by $2\pi$ and subtracting $1/4$ gives
$\Lambda(t)=\arcsin(t/(t+2))/(2\pi)$. Differentiating the Gaussian
density of variance $t$ at $t=1$, and writing $He_2(y)=y^2-1$,
$He_4(y)=y^4-6y^2+3$, we get
\[
 \E d(Y)^2He_2(Y)=2\Lambda'(1)=c=\frac1{3\pi\sqrt2},\qquad
 \E d(Y)^2He_4(Y)=4\Lambda''(1)=-\frac{7c}6 .
\]
Projecting $d(Y)^2$ onto the orthogonal polynomials $1,He_2,He_4$, of
squared norms $1,2,24$ under the inner product $\E[U(Y)V(Y)]$,
and dropping the nonnegative squared norm of the remainder gives
$\E d(Y)^4\ge\Lambda(1)^2+c^2(1/2+49/864)$. With
$\arcsin(1/3)\ge1/3+1/162$ this gives $\gamma_0>0.5952$
(Appendix~\ref{verification}).

\emph{Derivatives.} Let $\psi(x)$ be the mean label vector when the
$V_0$-component of the input to the maximisation is $x$, the noise on the
orthogonal complement being averaged out; $|\psi|\le\sqrt6$. Then
$f(w)=\frac{19}{20}\Psi(\beta w)$ with
$\Psi(x)=\E\,\psi(x+\sqrt{1-\beta^2}\,G')$, since a uniform label vector has
mean zero. This averaging makes the function smooth. We can move the
translation $x$ from $\psi$ to the Gaussian density in the integral.
The derivatives then fall on the density, and each is a polynomial
times a Gaussian, integrable against the bounded $\psi$. For unit
vectors $u_1,\ldots,u_r$ this gives
\[
 D^r\Psi(x)[u_1,\ldots,u_r]=(1-\beta^2)^{-r/2}\,
 \E\big[\psi\big(x+\sqrt{1-\beta^2}\,G'\big)\,
 He(G';u_1,\ldots,u_r)\big],
\]
where $He(G';u_1,\ldots,u_r)$ is the coefficient of $\epsilon_1\cdots
\epsilon_r$ in $\exp(\sum_k\epsilon_ku_k^\tr G'-|\sum_k\epsilon_ku_k|^2/2)$.
Its mean square is $\sum_\pi\prod_k u_k^\tr u_{\pi(k)}\le r!$, the sum
running over permutations of $\{1,\ldots,r\}$. To see this, multiply
two copies of the generating function, using parameters $\epsilon_i$
and $\eta_j$ with the same $G'$. Taking expectations gives
$\exp(\sum_{i,j}\epsilon_i\eta_j u_i^\tr u_j)$. The coefficient containing
every parameter once is exactly the permutation sum. By Cauchy--Schwarz,
$|D^rf|\le\frac{19}{20}\sqrt6\,\varrho^r\sqrt{r!}$ with
$\varrho=\beta/\sqrt{1-\beta^2}<4.219<4.22$. In the same way
$|D^rb|\le\frac{19}{20}\varrho^r\sqrt{r!}$, and the second moment
$\E[c\,c^\tr\mid w]$ of the label vector has derivatives of norm at most
$\frac{19}{20}\,6\,\varrho^r\sqrt{r!}$. For $K$ we subtract $ff^\tr$ and use
the product rule. This gives Table~\ref{derivtable}
(Appendix~\ref{verification}).
\end{proof}

\section{A Gaussian approximation for two random lines}\label{gauss}
Let $c_P=v_j$ if the point $P$ has label $j$ after both stages. Choose an
ordered pair of distinct lines $\ell_i,\ell_j$ uniformly at random,
independently of the coloring; we call them the \emph{target lines}. For an
array $v$ of point values put
\[
 \Delta v=q^{-1/2}\Big(\sum_{P\in\ell_i}v_P-\sum_{P\in\ell_j}v_P\Big).
\]
The following estimate averages over the ordered pair as well as over
the coloring. This freedom is essential, since we will use the
incidence identity to control the average effect of changing one point.
The second assertion will be used to control the size of $S$ in unions
of lines.

\begin{proposition}\label{cf}
Let $G,G'$ be independent standard Gaussian vectors in $V_0$, let
$Z=\sqrt{1-a}\,G+a\gamma g(G)+\sqrt\nu\,G'$, and let $\widehat Z$ be an
independent copy of $Z$. For every $t\in V_0$ with $|t|\le50$,
\[
 \big|\E e^{\ii t^\tr\Delta c}-\E e^{\ii t^\tr(Z-\widehat Z)}\big|
 \le3.5\cdot10^9(1+|t|)^3/\sqrt q .
\]
Moreover $|\E[\theta_Pb(W_P)]-as|\le10^3/\sqrt q$ for every point $P$.
\end{proposition}

Since $g(G)$ and $G$ are uncorrelated,
$\Cov(Z)=(1-a+a^2\gamma^2+\nu)I=I$. The three terms of $Z$ correspond to the
initial coloring, the response to the target line's own request, and the
remaining randomness. The proof proceeds by successive replacements: we
first replace the final random choices by Gaussian noise with the same
conditional mean and covariance (Section~\ref{replacement}), then the
first-stage vectors by Gaussian vectors (Section~\ref{swapsec}). The
identity $AA^\tr=qI+J$ then turns point sums into independent line vectors
with one common shift (Section~\ref{bridge}). Finally we compute the joint
effect of the lines meeting both targets (Section~\ref{grid}).

\subsection{Replacement}\label{replacement}
We use Lindeberg's replacement method~\cite{Lindeberg}; see~\cite{Chatterjee}
for a general form. Independent random inputs are replaced one at a time.
Suppose the old and the new input have the same joint moments up to
order $k$, meaning that the expectations of all monomials in the input
coordinates of degree at most $k$ agree. Then, conditionally on all other
inputs, the Taylor polynomials of order $k$ of a smooth test function at
the zero input have the same expectation. So the change of the expectation
is at most the sum of the two Taylor remainders. These bounds may be
averaged over the other inputs and over the targets.

\paragraph{The final sampling noise.}
Given the first stage, the vectors $c_P$ at the free points are independent,
with means $f(W_P)$ and covariances $K(W_P)$. Write $c_P=f(W_P)+\eta_P$ at a
free point and $\eta_P=0$ elsewhere, so that
$c_P=\sqrt{1-a}\,\xi_P+\theta_Pf(W_P)+\eta_P$. Conditional on the
first stage, replace the $\eta_P$ for \emph{free} $P\in\ell_i\triangle\ell_j$
by independent centred Gaussian vectors with covariance $K(W_P)$.
At the nonfree points $\eta_P$ remains zero. Thus the noise covariance on
$\ell_i\triangle\ell_j$ is $\theta_PK(W_P)$. With the test function
$e^{\ii x}$ and $k=2$ the change is at most
\[
 2q\cdot\frac{|t|^3}{6q^{3/2}}\Big((2\sqrt6)^3+(3\cdot6^2)^{3/4}\Big)
 \le\frac{51|t|^3}{\sqrt q},
\]
because $|\eta_P|\le2\sqrt6$, and a centred Gaussian vector $X$ whose
covariance has trace at most $6$ satisfies $\E|X|^3\le(3\cdot6^2)^{3/4}$.
The characteristic function of a centred Gaussian vector with covariance
$\Sigma$ is $e^{-t^\tr\Sigma t/2}$. This follows by applying the
one-dimensional Gaussian integral to $t^\tr X$, whose variance is
$t^\tr\Sigma t$. So it remains to approximate
$\E\exp(\ii t^\tr\cY-\cV)$, where
\begin{equation}\label{YV}
 \cY=\Delta\big(\sqrt{1-a}\,\xi+\theta f(W)\big),\qquad
 \cV=\frac1{2q}\sum_{P\in\ell_i\triangle\ell_j}\theta_P\,t^\tr K(W_P)t .
\end{equation}
Throughout, $\cV\ge0$. Hence all exponentials below have modulus at most
one, and $|e^u-e^{u'}|\le|u-u'|$ for complex $u,u'$ with nonpositive real
parts.

\subsection{Replacing the first stage}\label{swapsec}
\begin{lemma}\label{rowmoments}
Let $\psi$ be a fixed array of vectors on the points, and write $\E_{ij}$
for the expectation over the targets. Then
\[
 \E_{ij}|\Delta\psi|^2\le4\langle|\psi|^2\rangle,\qquad
 \E_{ij}|\Delta\psi|^3\le192\sqrt q\,\langle|\psi|^3\rangle,\qquad
 \E_{ij}|\Delta\psi|\le2\sqrt q\,\langle|\psi|\rangle,
\]
and $\E_{ij}\frac1{2q}\sum_{P\in\ell_i\triangle\ell_j}|\psi_P|=
\langle|\psi|\rangle$.
\end{lemma}

\begin{proof}
The mean squared difference of two distinct line sums equals $2N/(N-1)$
times their variance over a random line, and by~\eqref{variance} this
variance is $\frac qN\sum_P|\psi_P-\bar\psi|^2$. So
$\E_{ij}|\Delta\psi|^2=\frac2{N-1}\sum_P|\psi_P-\bar\psi|^2\le
4\langle|\psi|^2\rangle$. For the third moment fix $u>0$. The points with
$|\psi_P|\le u/(4\sqrt q)$ contribute at most $u/2$ to $|\Delta\psi|$, as
the common point of the targets cancels. Applying the square bound to the
other points gives $\Prb_{ij}(|\Delta\psi|>u)\le16u^{-2}\langle|\psi|^2
\one\{|\psi|>u/(4\sqrt q)\}\rangle$. Integrating against $3u^2\,du$ yields
the claim, since $X^3=\int_0^\infty3u^2\one\{X>u\}\,du$ for $X\ge0$.
Finally, of the $N(N-1)$ ordered pairs of distinct lines,
$2(q+1)q^2$ contain a given point on exactly one line. Thus
$\Prb_{ij}(P\in\ell_i\triangle\ell_j)=2q/N$. Summing over $P$ gives
the last identity, and the triangle inequality gives the bound on
$\E_{ij}|\Delta\psi|$.
\end{proof}

\begin{lemma}\label{swap}
In~\eqref{YV} replace the pairs $(\xi_P,\theta_P)$ by independent pairs
consisting of a standard Gaussian vector in $V_0$ and an independent
Bernoulli variable of mean $a$. For $|t|\le50$ this changes
$\E\exp(\ii t^\tr\cY-\cV)$ by at most
$(3.4\cdot10^9|t|^3+1.4\cdot10^7|t|+1)/\sqrt q$, and it changes
$\E b(W_P)$ by at most $3\cdot10^6/q$, for every point $P$.
\end{lemma}

\begin{proof}
Both laws have $\E\xi=0$, $\E\xi\xi^\tr=I$, $\E\theta=\E\theta^2=a$ and
$\E\theta\xi=0$, and in both $\|\xi\|_8\le\sqrt8$, as
$\E|G|^8=1920\le8^4$. We change the pairs one at a time. At the point $Q$
being changed we interpolate from $(0,0)$ to $(z,e)$ by $(vz,ve)$,
$0\le v\le1$, where $(z,e)$ has either law; all other pairs are
independent, of either type. The score $W_Q$ does not depend on $v$. Every
other score $W_P$ is affine in $v$, and we write $\dot W_P$ for its
derivative. Only its term on the unique ray $PQ$ changes, because each
ordered triple has distinct points. Let $S_1=\sum_R\xi_R$ over
$R\in PQ\setminus\{P,Q\}$. Expanding the three positions of $Q$ in a
triple,
\[
 \dot W_P=-\frac1{\sqrt{12}\,q^2}\Big[z\Big(|S_1|^2-\sum_R|\xi_R|^2\Big)
 +2\Big(S_1S_1^\tr-\sum_R\xi_R\xi_R^\tr\Big)z\Big],
\]
so $|\dot W_P|\le3|z|(|S_1|^2+\sum_R|\xi_R|^2)/(\sqrt{12}\,q^2)$.

We claim $\|S_1\|_8^8\le1921q^4$. Expand $\E|S_1|^8=\E(\sum_{R,R'}
\xi_R^\tr\xi_{R'})^4$ over $8$-tuples of points, and group the tuples by
the partition of the eight positions into classes of equal points. A
partition with a class of size one contributes zero. The $105$ perfect
matchings, with distinct points in distinct classes, contribute
$1920\,n(n-1)(n-2)(n-3)$ in total, where $n=q-1$: their values depend only
on second moments, and for Gaussian vectors $\E|S_1|^8=1920n^4$ exactly,
while the other partitions contribute $O(n^3)$. The remaining $610$
partitions have at most three classes. By H\"older's inequality
$\E\prod_{k=1}^8|X_k|\le\prod_{k=1}^8\|X_k\|_8$, even for dependent
variables, so each such partition contributes at most $8^4n^3$. This
proves the claim. Consequently, using the independence of $z$,
\[
 \|\dot W_P\|_4\le\frac{3\sqrt8\,(1921^{1/4}+8)}{\sqrt{12}\,q}\le\frac{36}q .
\]

Write $\Xi$ for the exponent $\ii t^\tr\cY-\cV$ along the interpolation.
At a point $P\ne Q$ the fields $\theta_Pf(W_P)$ and
$\theta_Pt^\tr K(W_P)t$ have $r$-th derivatives in $v$ of norm at most
$\varphi_r|\dot W_P|^r$ and $\kappa_r|t|^2|\dot W_P|^r$ (Table
\ref{derivtable}). At $Q$ only first derivatives occur:
$\sqrt{1-a}\,z+ef(W_Q)$ and $e\,t^\tr K(W_Q)t$. Split $\Xi'=\sum_{k=1}^4A_k$
as follows. The first two terms come from $\ii t^\tr\cY$, with $A_1$
from $P\ne Q$ and $A_2$ from $Q$. Split $-\cV$ in the same way to get
$A_3,A_4$. Changing the input at $Q$ can affect the score of every
other point $P$ through the ray $PQ$. For fixed targets, however,
$A_1$ and $A_3$ involve only scores at points of
$(\ell_i\triangle\ell_j)\setminus\{Q\}$. With the random inputs fixed,
apply Lemma~\ref{rowmoments} to average over the targets, then average
over the inputs. Since
$Q\in\ell_i\triangle\ell_j$ with probability at most $2.001/q$,
\begin{align*}
 \E|A_1|^3&\le192\sqrt q\,|t|^3\varphi_1^3(36/q)^3\le8.7\cdot10^9\,
 |t|^3q^{-5/2}, &
 \E|A_2|^3&\le\frac{2.001}q\,\frac{|t|^3}{q^{3/2}}\big(\sqrt{6}+\sqrt6\big)^3
 \le\frac{240\,|t|^3}{q^{5/2}},\\
 \E|A_3|^3&\le1.0001\,\kappa_1^3|t|^6(36/q)^3\le1.9\cdot10^{10}|t|^6q^{-3},&
 \E|A_4|^3&\le\frac{2.001}q\Big(\frac{3|t|^2}q\Big)^3\le\frac{60\,|t|^6}{q^4}.
\end{align*}
The triangle inequality for $\|\cdot\|_3$ (Minkowski's inequality)
now gives, for $|t|\le50$,
\[
 \|\Xi'\|_3\le |t|q^{-5/6}
 \left(2060+7+(2670+4)\,50q^{-1/6}\right)
 \le2100|t|q^{-5/6}.
\]
Thus $\E|\Xi'|^3\le10^{10}|t|^3q^{-5/2}$. Similarly, by
Lemma~\ref{rowmoments},
\[
 \|\Xi''\|_2\le\big(1.53\cdot10^5|t|+8.2\cdot10^5|t|^2\big)q^{-2},\qquad
 \E|\Xi'''|\le4.02\cdot10^7|t|\,q^{-5/2}+3.2\cdot10^8|t|^2q^{-3} ,
\]
using $2\varphi_2\cdot36^2\le1.53\cdot10^5$, $\kappa_2\cdot36^2\le8.2\cdot10^5$
and $2.001\varphi_3\cdot36^3\le4.02\cdot10^7$. The third derivative of
$e^\Xi$ is $e^\Xi(\Xi'^3+3\Xi'\Xi''+\Xi''')$, so its expected modulus
is at most $\E|\Xi'|^3+3\|\Xi'\|_2\|\Xi''\|_2+\E|\Xi'''|$. The terms
carrying an extra factor $q^{-1/3}$ or $q^{-1/2}$ are at most $q^{-5/2}$ in
total, for $|t|\le50$. Hence the expected modulus is at most
$(10^{10}|t|^3+4.02\cdot10^7|t|+1)q^{-5/2}$, uniformly in $v$. The
order-two Taylor polynomials at $v=0$ have equal expectations under the two
laws. For each law use the integral remainder
\[
 R_2=\tfrac12\int_0^1(1-v)^2
 \frac{d^3}{dv^3}e^{\Xi(v)}\,dv .
\]
Taking expectations of absolute values under the integral gives
the factor $1/6$ in the bound for $\E|R_2|$. Summing over both laws
and at most $1.0001q^2$ points proves the first assertion.

For the scalar assertion the score at $P$ does not change if $Q=P$.
For $Q\ne P$ the third derivative of $b(W_P)$ is bounded by
$\omega_3|\dot W_P|^3$. Summing $\frac26\,\omega_3\,(36/q)^3$ over at most
$1.0001q^2$ points $Q$ gives at most $3\cdot10^6/q$.
\end{proof}

\subsection{From points to line variables}\label{bridge}
Now the $\xi_P$ are independent standard Gaussian vectors in $V_0$, and the
$\theta_P$ are independent Bernoulli variables of mean $a$, independent of
them. Put $X_h=q^{-1/2}\sum_{P\in\ell_h}\xi_P$ for every line $\ell_h$ and
$B_P(X)=q^{-1/2}\sum_{\ell_h\ni P}g(X_h)$. We show that
\begin{equation}\label{WB}
 \|W_P-B_P(X)\|_2\le7/\sqrt q .
\end{equation}
Fix $P$. The vectors $X^-_h=X_h-\xi_P/\sqrt q$, $\ell_h\ni P$, are
independent standard Gaussian vectors, independent of $\xi_P$. The part of
$g(X^-_h)$ with three distinct indices is $W_{hP}$, and it is orthogonal to
the rest, since a product over three distinct independent centred vectors
has mean zero against any term involving at most two of them. Two ordered
triples contribute to $\E|W_{hP}|^2$ only if they consist of the same
points. For a fixed triple the six orderings of the second contribute $48$
in total (two of them $16$ each, four of them $4$ each), hence
$\E|W_{hP}|^2=4q(q-1)(q-2)/q^3$, while $\E|g(X^-_h)|^2=4$. So
$\E|W_{hP}-g(X^-_h)|^2\le12/q$. These errors are centred and independent
over the $q+1$ rays, so their normalised sum has mean square at most
$12.01/q$.

We also need to bound the effect of the common shift
$\delta=\xi_P/\sqrt q$. For $G$ standard Gaussian independent of $\delta$,
put $u=1/q$ and $\cD=g(G+\delta)-g(G)$. Expanding the cubic gives
\[
 \E[\cD\mid\delta]=-\frac{|\delta|^2\delta}{\sqrt{12}},\qquad
 \E[\cD\mid G]=-\sqrt3\,uG .
\]
The latter identity and $\E[g(G)G^\tr]=0$ give $\E[\cD^\tr g(G)]=0$.
Now $G+\delta$ has the law of $\sqrt{1+u}\,G$, and
$g(\sqrt{1+u}\,G)=(1+u)^{3/2}g(G)-\sqrt3\,u\sqrt{1+u}\,G$.
Consequently
\[
 \E|\cD|^2=4(1+u)^3+12u^2(1+u)-4=12u+24u^2+16u^3.
\]
If we sum $q+1$ such differences with independent $G$'s and the same
$\delta$, and divide by $\sqrt q$, each cross term before normalisation
has expectation $\E|\E[\cD\mid\delta]|^2=16u^3$. Thus the mean square
of the normalised sum is $(1+u)(12u+40u^2+16u^3)\le12.01/q$.
The triangle inequality now gives~\eqref{WB}.

The joint law of the $X_h$ equals that of $Y_h+G_{\mathrm c}/\sqrt q$,
where the $Y_h$, one for each line, and $G_{\mathrm c}$ are independent
standard Gaussian vectors. Indeed both are centred Gaussian arrays with
covariance $(\one\{h=h'\}+1/q)\,I$ between the entries $h$ and $h'$, by
$AA^\tr=qI+J$. The shift cancels in $X_i-X_j$. Removing it from the scores
costs at most $3.5/\sqrt q$ in $L^2$ norm at each point, by the computation
just made with $\delta=G_{\mathrm c}/\sqrt q$. Thus we pass in two steps to
the scores $B_P(Y)$. By Lemma~\ref{rowmoments} and Table~\ref{derivtable},
the change in $\E\exp(\ii t^\tr\cY-\cV)$ is at most
\[
 \big(2\varphi_1|t|+1.0001\,\kappa_1|t|^2\big)(7+3.5)/\sqrt q
 \le(700|t|+2600|t|^2)/\sqrt q .
\]

\paragraph{The one-point estimate.}
In the original model $\theta_P$ and $W_P$ are independent, and therefore
$\E[\theta_Pb(W_P)]=a\,\E b(W_P)$. By Lemma~\ref{swap} and the two score
estimates, $\E b(W_P)$ differs from $\E b(B_P(Y))$ by at most
$3\cdot10^6/q+\omega_1(7+3.5)/\sqrt q$. Now $B_P(Y)$ is a normalised sum
of $q+1$ independent copies of $g(G)$. Replacing them by standard Gaussian
vectors (the moments up to order two agree) costs at most
$(q+1)\,\omega_3(\E|g(G)|^3+\E|G|^3)/(6q^{3/2})\le2700/\sqrt q$, since
$\E|g(G)|^4=344$ and $\E|G|^4=24$. The result has the law of
$\sqrt{1+1/q}\,G$, and rescaling costs at most $\omega_1\E|G|/(2q)$.
As $\E b(G)=s$, we obtain
$|\E[\theta_Pb(W_P)]-as|\le a\cdot2900/\sqrt q<10^3/\sqrt q$.

\subsection{The Gaussian calculation on a grid}\label{grid}
We now have independent standard Gaussian vectors $Y_h$, one for each line
$\ell_h$, and independent Bernoulli variables $\theta_P$, and we consider
\begin{equation}\label{gridexp}
 \E\exp\Big(\ii t^\tr\big(\sqrt{1-a}(Y_i-Y_j)+\Delta(\theta f(B))\big)
 -\cV(B)\Big),\qquad B_P=B_P(Y),
\end{equation}
where $\cV(B)$ is defined as in~\eqref{YV} with the scores $B_P$. Let
$\bar K=\E K(G)$ and $K_0=a\E[f(G)f(G)^\tr]-a^2\gamma^2I$; then
$K_0+a\bar K=\nu I$ by Lemma~\ref{regression}. We show that~\eqref{gridexp}
differs by at most $1.2\cdot10^5(1+|t|)^3/\sqrt q$ from the characteristic
function at $t$ of
\begin{equation}\label{gridlimit}
 \sqrt{1-a}(Y_i-Y_j)+a\gamma\big(g(Y_i)-g(Y_j)\big)+\Gamma_1-\Gamma_2 ,
\end{equation}
where $\Gamma_1,\Gamma_2$ are independent centred Gaussian vectors with
covariance $\nu I$, independent of $Y_i,Y_j$. This vector has the law of
$Z-\widehat Z$. Adding the costs of the four steps,
\[
 51|t|^3+\big(3.4\cdot10^9|t|^3+1.4\cdot10^7|t|+1\big)
 +\big(700|t|+2600|t|^2\big)+1.2\cdot10^5(1+|t|)^3
 \le3.5\cdot10^9(1+|t|)^3,
\]
divided by $\sqrt q$, proves Proposition~\ref{cf}.

The common point of the targets cancels. Number the other points of
$\ell_i$ as $P_1,\ldots,P_q$ and those of $\ell_j$ as $Q_1,\ldots,Q_q$, and
write $Y_{uv}$ for the vector $Y_h$ of the line $\ell_h=P_uQ_v$. These $q^2$
lines are distinct and different from $\ell_i$ and $\ell_j$, and together
with $\ell_i$ and $\ell_j$ they are all lines through the points $P_u$ and
$Q_v$. With $A_{uv}=g(Y_{uv})$,
\[
 B_{P_u}=q^{-1/2}\Big(g(Y_i)+\sum_vA_{uv}\Big),\qquad
 B_{Q_v}=q^{-1/2}\Big(g(Y_j)+\sum_uA_{uv}\Big).
\]
Condition on $Y_i$, $Y_j$ and the $\theta_P$, and replace the $q^2$
independent cells $A_{uv}$ one at a time by independent standard Gaussian
vectors. The moments up to order three agree, since $g$ is odd and $g(G)$
has covariance $I$. A cell enters one row score and one column score with
coefficient $q^{-1/2}$. So the $r$-th derivative of the exponent in a unit
direction of the cell is at most
$(2\varphi_r|t|+\kappa_r|t|^2q^{-1/2})\,q^{-(r+1)/2}$.
Writing $\Xi$ for this exponent, we have
\[
 (e^\Xi)^{(4)}=e^\Xi\big(\Xi^{(4)}+4\Xi'\Xi'''+3(\Xi'')^2+
             6(\Xi')^2\Xi''+(\Xi')^4\big).
\]
Only the term from $2\varphi_4|t|$ can be of order $q^{-5/2}$.
The others have at least an additional factor $q^{-1/2}$ and
sum in modulus to at most $q^{-5/2}$ for $|t|\le50$. Hence the fourth
derivative has modulus at most $(7400|t|+1)q^{-5/2}$. With $\E|G|^4=24$ and
$\E|g(G)|^4=344$, the order-three Taylor expansion and the summation over
the cells cost at most
$q^2\cdot\frac{368}{24}(7400|t|+1)q^{-5/2}\le(1.14\cdot10^5|t|+16)/\sqrt q$.

After the replacement the normalised row sums $q^{-1/2}\sum_vA_{uv}$ and
column sums $q^{-1/2}\sum_uA_{uv}$ are jointly Gaussian. Within each family
they are independent standard vectors, and each row sum has covariance $I/q$
with each column sum. So they have the same joint law as $R_u-\bar R+G_*$
and $C_v-\bar C+G_*$, where the $R_u,C_v$ are independent standard Gaussian
vectors, $\bar R,\bar C$ are their averages, and $G_*$ is an independent
centred Gaussian vector with covariance $I/q$. We now average over
$Y_i,Y_j$ and the $\theta_P$ as well. For the rows put
$\epsilon=G_*-\bar R+g(Y_i)/\sqrt q$, so that $B_{P_u}=R_u+\epsilon$ and
$\E|\epsilon|^2=12/q$. By Taylor's formula,
\[
 q^{-1/2}\sum_u\theta_{P_u}f(R_u+\epsilon)=q^{-1/2}\sum_u\theta_{P_u}f(R_u)
 +a\gamma\sqrt q\,\epsilon+\epsilon',\qquad\E|\epsilon'|\le423/\sqrt q .
\]
Indeed the quadratic remainder is at most $\sqrt q\,\frac{\varphi_2}2
|\epsilon|^2$, of mean at most $354/\sqrt q$. For the linear term let $f'$
be the derivative matrix of $f$; integrating by parts in each coordinate,
using $-(e^{-x^2/2})'=xe^{-x^2/2}$, gives
$\E f'(G)=\E[f(G)G^\tr]=\gamma I$. By independence,
$\E\|q^{-1}\sum_u\theta_{P_u}f'(R_u)-a\gamma I\|_{\mathrm F}^2\le
4\varphi_1^2/q$, where $\|\cdot\|_{\mathrm F}$ is the Frobenius norm.
Cauchy--Schwarz then bounds the error of the linear term by
$\sqrt q\cdot2\varphi_1q^{-1/2}\cdot\sqrt{12/q}\le69/\sqrt q$, without any
assumption on the dependence between $\epsilon$ and the $R_u$.

In the same way
$\E\|q^{-1}\sum_u\theta_{P_u}K(R_u+\epsilon)-a\bar K\|\le\kappa_1\E|\epsilon|
+\sqrt{4\cdot36/q}\le265/\sqrt q$. With the same bounds for the columns,
replacing $\cV(B)$ by $a\,t^\tr\bar Kt$ costs at most $265|t|^2/\sqrt q$,
and $\exp(-a\,t^\tr\bar Kt)$ is the characteristic function of the
difference of two independent centred Gaussian vectors with covariance
$a\bar K$.

Subtracting the column expansion from the row expansion, the terms in $G_*$
cancel. What remains is $a\gamma(g(Y_i)-g(Y_j))$, plus the difference of two
independent normalised sums of $q$ independent copies of
$\zeta=\theta f(G)-a\gamma G$, with $\theta$ independent of $G$, plus the
two errors $\epsilon'$, which cost at most $846|t|/\sqrt q$. The vector
$\zeta$ is centred with covariance $K_0$. Replacing all $2q$ copies by
Gaussian vectors with covariance $K_0$ costs at most
$2q\cdot|t|^3(20.9+4.2)/(6q^{3/2})\le8.4|t|^3/\sqrt q$, since
$\E|\zeta|^3\le(\sqrt6+a\gamma\,24^{1/4})^3\le20.9$ and
$\operatorname{tr}K_0\le6a$. In total the cost is at most
$(1.14\cdot10^5|t|+16+846|t|+265|t|^2+8.4|t|^3)/\sqrt q\le
1.2\cdot10^5(1+|t|)^3/\sqrt q$, and the Gaussian vectors combine
to~\eqref{gridlimit} because $K_0+a\bar K=\nu I$.

\section{Counting equal profiles}\label{collisions}
Let $X\in\Z^4$ be the difference of the counts of the colors $1,\ldots,4$ on
the two target lines; the targets are matched exactly when $X=0$. Let $L_0$
be the matrix with columns $v_j-v_7$, $1\le j\le4$. A point of color
$j\in\{1,\ldots,4\}$ has vector $v_7+L_0e_j$ and a point of color $0$ has
vector $v_7$, so $\Delta c=L_0X/\sqrt q$. Recall that
$\Sigma_7=\frac17I-\frac1{49}J$ is the covariance matrix of the indicator
vector of the colors $1,\ldots,4$ for a uniform label. Since the label
vectors have covariance $I$, we have $L_0\Sigma_7L_0^\tr=I$. The eigenvalues
of $\Sigma_7$ are $1/7$, with multiplicity three, and $3/49$. Hence
$\det\Sigma_7=s/7^4$, $|\det L_0|=49/\sqrt s$ and
$|L_0^{-\tr}w|^2=w^\tr\Sigma_7w\in[\,3|w|^2/49,\,|w|^2/7\,]$. Let
$\delta_Z=\int_{\R^4}p_Z^2$, where $p_Z$ is the density of $Z$; this is the
density of $Z-\widehat Z$ at zero.

\begin{lemma}\label{fourier}
$|q^2\Prb(X=0)-49\delta_Z/\sqrt s|<7\cdot10^{-5}$.
\end{lemma}

\begin{proof}
For an integer vector $X$, the average of $e^{\ii u^\tr X}$ over
$u\in[-\pi,\pi]^4$ is the indicator of $X=0$. Substituting $u=w/\sqrt q$,
\[
 q^2\Prb(X=0)=\frac1{(2\pi)^4}\int_{\sqrt q[-\pi,\pi]^4}
 \E e^{\ii(L_0^{-\tr}w)^\tr\Delta c}\,dw .
\]
Make the change of variables $t=L_0^{-\tr}w$ in this integral,
with Jacobian $|\det L_0|=49/\sqrt s<75$ for $dw$. For the limiting
variable $Z-\widehat Z$, integration over all of $\R^4$ gives
$|\det L_0|\delta_Z$ by Fourier inversion. Here the inversion needs
only the Gaussian integral. Condition on the part other than the
independent Gaussian of covariance $2\nu I$, say on its value $x$.
The integral of $e^{\ii t^\tr x-\nu|t|^2}$ divided by $(2\pi)^4$
is $(4\pi\nu)^{-2}e^{-|x|^2/(4\nu)}$, the conditional density at zero.

On $|t|\le50$, we have $|w|\le7|t|/\sqrt3$ and hence
$\max_j |u_j|\le1/20$ for $u=w/\sqrt q$. The volume of this ball
in $t$ is $\pi^2\cdot50^4/2$. By Proposition~\ref{cf} the error contributed
by the ball is at most
\[
 \frac{75\cdot50^4}{32\pi^2}\,
 \frac{3.5\cdot10^9\cdot51^3}{\sqrt q}<6.9\cdot10^{-5}.
\]

Off their common point the targets have $2q$ points. At least $0.45q$
are free, except with probability at most $e^{-q/400}$ by~\eqref{bd}.
Fix the targets and a first stage with this many free points. On the
inner cube $\max_j|u_j|\le1/20$,~\eqref{single} bounds the conditional
characteristic function in modulus by
\[
 \exp\big(-0.45(1-1/1200)|t|^2/40\big)\le e^{-|t|^2/90},
 \qquad |t|^2=q\,u^\tr\Sigma_7u .
\]
The limiting characteristic function has modulus at most
$e^{-\nu|t|^2}\le e^{-|t|^2/90}$. Integrating both bounds outside
$|t|\le50$ in polar coordinates costs at most
\[
 \frac{2\cdot75\cdot90^2}{16\pi^2}
       (1+2500/90)e^{-2500/90}<2\cdot10^{-7}.
\]
Outside the inner cube use the first bound of~\eqref{single}, giving
$e^{-0.45q c_1/400}\le e^{-q/1440000}$. This part of the actual integral
and the exceptional event together cost at most
$2q^2e^{-q/1440000}<10^{-30}$, since the normalised volume of the
original integration region in $w$ is $q^2$. Adding the bounds proves
the lemma.
\end{proof}

\paragraph{A positive series for the density.}
Write $Z=Z_0+\sqrt\nu\,G'$ with $Z_0=\sqrt{1-a}\,G+a\gamma g(G)$. We evaluate
the density at zero by conditioning on the two copies of $Z_0$. The variable
$x=|G|^2/2$ has density $xe^{-x}$ on $(0,\infty)$, and
$Z_0=G\,\big(\sqrt{1-a}+a\gamma(6-2x)/\sqrt{12}\big)$, so $|Z_0|^2=4\nu
z(x)$ with
\[
 z(x)=\frac{x\,(3+a\gamma(6-2x))^2}{24\nu}=\frac{x\,(306-22x)^2}{35496}.
\]
The direction of $Z_0$ is that of $\pm G$, so the directions of the two
copies are independent and uniform on the unit sphere of $\R^4$, also
conditionally on their lengths. Their inner product $u$ has the law
of one coordinate of a uniform point of the unit sphere in $\R^4$.
Slicing the sphere at angle $\theta$ gives a density proportional to
$\sin^2\theta\,d\theta$, hence $2\sqrt{1-u^2}/\pi$ on $[-1,1]$ for
$u=\cos\theta$. Integration by parts gives the ratio
$(2j-1)/(2j+2)$ of consecutive even moments, so
$\E u^{2j}=(2j)!/(4^jj!(j+1)!)$.
Conditionally on $x,x',u$ the Gaussian density at zero, multiplied by
$(4\pi\nu)^2$, is $\exp(-z-z'+2u\sqrt{zz'})$, where $z=z(x)$ and $z'=z(x')$.
Averaging over $u$ removes the odd terms of the exponential series. All
remaining terms are nonnegative, so we may integrate term by term:
\begin{equation}\label{series}
 (4\pi\nu)^2\delta_Z=\sum_{j\ge0}\frac{\big(\int_0^\infty xz(x)^j
 e^{-x-z(x)}dx\big)^2}{j!\,(j+1)!}.
\end{equation}
We restrict both radii to $x,x'\le18$ at a cost of at most $38e^{-18}$,
since the conditional exponential is at most one and
$\int_{18}^\infty xe^{-x}\,dx=19e^{-18}$. On $[0,18]$ we have
$0\le z\le6$. For $j\ge26$ the terms are at most $36^j/(j!(j+1)!)$
and these bounds decrease by a factor of at least two at each step.
Their sum is thus at most $2\cdot36^{26}/(26!\,27!)$. In the first
$26$ terms we use the degree-$80$ Taylor polynomial of $e^{-y}$ at
zero, evaluated at $y=x+z(x)$. This is an upper bound because the
next derivative is negative. We integrate exactly. The computation in
Appendix~\ref{verification} gives
\[
 (4\pi\nu)^2\delta_Z<0.0433391,\qquad
 \frac{49\,\delta_Z}{2s^{3/2}}<0.448762 .
\]
Multiplying the probability for a random pair by $\binom N2$ and using
Lemma~\ref{fourier},
\[
 \frac{\E B}{sN}\le\Big(1+\frac1q\Big)\Big(0.448762+\frac{7\cdot10^{-5}}{2s}\Big)
 <0.44886 ,
\]
and by Markov's inequality
\begin{equation}\label{collision}
 \Prb(B<0.449\,sN)\ge1-\frac{\E B}{0.449\,sN}>3.1\cdot10^{-4}.
\end{equation}
For comparison, if the points receive independent colors with
probabilities $s,1/7,\ldots,1/7$, then $\Delta c$ is a normalised sum of
$2q$ independent centred vectors with covariance $I$, its characteristic
function tends to $e^{-|t|^2}$, the first bound of~\eqref{single} makes the
tails of the integral uniformly small, and the argument of
Lemma~\ref{fourier} gives the limit $49/(32\pi^2s^{3/2})\approx0.553$ for
$\E B/(sN)$.

\section{Proof of Theorem~\ref{main}}\label{finish}

\subsection{Uniform control on unions of lines}\label{sec:unions}
Put $\sigma=61s/64=183/448$. There are at most $(N+1)^q+1\le
e^{2.01q\log q}$ sets that are either the whole point set or a union of at
most $q$ lines.

\begin{lemma}\label{spread}
Except with probability at most $10^{-9}$,
\[
 \big|\,|S\cap\cU|-\sigma|\cU|\,\big|\le0.00006N
\]
simultaneously for the whole point set $\cU$ and for every union $\cU$ of at
most $q$ lines.
\end{lemma}

\begin{proof}
Let $\epsilon_0=10^{-5}$ and let $I_P$ indicate that $P$ is a core point.
Given the first stage, the second-stage choices are independent, and the
conditional mean of $|S\cap\cU|/N$ is
\[
 M_\cU=N^{-1}\sum_{P\in\cU}\big(I_P+\theta_Pb(W_P)\big).
\]
By~\eqref{bd} and the union bound,
$\max_\cU\big||S\cap\cU|/N-M_\cU\big|\le\epsilon_0$ except with probability
$2e^{2.01q\log q-2\epsilon_0^2N}<10^{-10}$. Since $\E I_P=135/448$ and
$135/448+as=\sigma$, Proposition~\ref{cf} gives
$|\E M_\cU-\sigma|\cU|/N|\le10^3/\sqrt q$. It remains to show that every
$M_\cU$ is close to its mean, simultaneously for all $\cU$. A change at one
point affects scores everywhere, so we first approximate the scores by a
function that changes little in Euclidean norm when few first-stage choices
change.

\emph{Approximating the scores.} Let $A_0=(A-(q+1)J/N)/\sqrt q$. Then
$A_0^\tr A_0=I-J/N$, so $A_0$ and $A_0^\tr$ have norm at most one on arrays
of vectors. For a line $\ell_j$ let $W^\circ_j$ be its request formed with
all ordered triples of distinct points of $\ell_j$, with no point omitted,
and let $X_j=q^{-1/2}\sum_{P\in\ell_j}\xi_P$. At a free point $\xi_P=0$, so
$W_P=(A^\tr W^\circ)_P/\sqrt q$ exactly; only free points matter in
$M_\cU$. On one line $\ell_j$ put
$M_1=q^{-1}\sum_{P\in\ell_j}\xi_P\xi_P^\tr-I$ and
$T_3=q^{-3/2}\sum_{P\in\ell_j}|\xi_P|^2\xi_P$. Expanding $|X_j|^2X_j$ and
separating the three kinds of coincidences among the indices,
\[
 \sqrt{12}\,\big(W^\circ_j-g(X_j)\big)=2M_1X_j+(\operatorname{tr}M_1)X_j
 -2T_3 .
\]
Here are details of the moment estimates. If $|X_j|>u$ then some
coordinate has modulus greater than $u/2$. Each point changes that
coordinate by at most $2\sqrt{8/q}$, so~\eqref{bd} yields
$\Prb(|X_j|>u)\le8e^{-u^2/64.1}$. Put $n=q+1$. In the fourth moment of a
sum of independent centred vectors only single indices and pairs of
repeated indices contribute. Since $\E|\xi|^2=4$ and
$\E(\xi^\tr\xi')^2=4$ for independent copies, we obtain
\[
 \E|X_j|^4\le\frac{64n+(16+2\cdot4)n(n-1)}{q^2}\le24.1 .
\]
For an entry $Z$ of $\xi\xi^\tr-I$ we have $\E Z=0$ and $|Z|\le8$.
The fourth moment of the sum of $n$ copies is at most
$(n+3n(n-1))8^4\le12300q^2$. Since
$M_1=q^{-1}\sum_{P\in\ell_j}(\xi_P\xi_P^\tr-I)+I/q$, Cauchy--Schwarz over
the $16$ entries gives
\[
 \E\|M_1\|_{\mathrm F}^4\le
 8\big(16^2\cdot12300/q^2+16/q^4\big)\le2.6\cdot10^7/q^2 .
\]
Also $|T_3|^2\le512n^2/q^3\le520/q$. Using
$|\operatorname{tr}M_1|\le2\|M_1\|_{\mathrm F}$ and Cauchy--Schwarz in
the expansion above gives
$\E|W^\circ_j-g(X_j)|^2\le(32\sqrt{2.6\cdot10^7\cdot24.1}+8\cdot520)/(12q)
\le7\cdot10^4/q$.

The $W^\circ_j$ are centred and pairwise uncorrelated. Indeed, different
lines have just one point in common, so products of triples from two
such lines always have an index occurring once. The count of the six
permutations in Section~\ref{bridge} uses only second moments and gives
$\E|W^\circ_j|^2=4(q+1)q(q-1)/q^3\le4$. Thus the common vector
$(q+1)\sum_jW^\circ_j/(N\sqrt q)$, by which $A^\tr W^\circ/\sqrt q$ and
$A_0^\tr W^\circ$ differ, has mean square at most $4.01/q$; the same holds
for $X_j-(A_0\xi)_j$. Let $g_\circ(x)=g(x)$ for $|x|\le80$ and
$g_\circ(x)=g(80x/|x|)$ otherwise. Since the derivative of $g$ has norm at
most $(6+3|x|^2)/\sqrt{12}$ and radial projection is $1$-Lipschitz,
$g_\circ$ is $5545$-Lipschitz. For $|x|>80$ we have
$|g(x)-g_\circ(x)|\le2|x|^3/\sqrt{12}$. With $R=|X_j|$ the error
in mean square is therefore at most
\[
 \tfrac13\E[R^6\one\{R>80\}]=\tfrac13\left(
 80^6\Prb(R>80)+\int_{80}^\infty 6u^5\Prb(R>u)\,du\right)<10^{-31}
\]
by the preceding tail bound and two integrations by parts.
Put $\widetilde W=A_0^\tr g_\circ(A_0\xi)$, with $g_\circ$ applied on each
line. Adding the four errors,
\[
 \frac1N\E\sum_P\theta_P|W_P-\widetilde W_P|^2
 \le4\Big(\frac{4.01+7\cdot10^4+5545^2\cdot4.01}q+10^{-31}\Big)
 \le10^{-30}.
\]
Let $\widetilde M_\cU$ be defined like $M_\cU$ with the scores
$\widetilde W$. Since $b$ is $4.1$-Lipschitz, Cauchy--Schwarz gives
$\E\max_\cU|M_\cU-\widetilde M_\cU|\le4.1\cdot10^{-15}$, so this maximum
exceeds $\epsilon_0$ with probability at most $4.1\cdot10^{-10}$.

\emph{Concentration.} Changing the first-stage choices at $k$ points
changes the array $\xi$ by at most $2\sqrt8\sqrt k$ in Euclidean norm, hence
$\widetilde W$ by at most $3.14\cdot10^4\sqrt k$, and $\widetilde M_\cU$ by
at most $(2k+4.1\sqrt N\cdot3.14\cdot10^4\sqrt k)/N\le1.3\cdot10^5
\sqrt{k/N}$. Fix $\cU$ and let $\mu$ be a median of $\widetilde M_\cU$, so
each of the two closed half-lines at $\mu$ has probability at least
$1/2$. Let $e$ be the least number of first-stage choices that must be
changed to reach $\widetilde M_\cU\le\mu$. Changing one choice changes $e$
by at most one, and $\Prb(e=0)\ge1/2$, so~\eqref{bd} gives
$\E e\le\sqrt N$. To exceed $\mu+\epsilon_0$ requires
$e\ge(\epsilon_0/(1.3\cdot10^5))^2N\ge5.9\cdot10^{-21}N$, and~\eqref{bd}
bounds the probability of this by $\exp(-6.7\cdot10^{-41}N)$. The lower
tail is treated in the same way. Summed over all $\cU$, these
probabilities are negligible. As $0\le\widetilde M_\cU\le1$, its mean is
within $2\epsilon_0$ of $\mu$.

Altogether, except with probability at most $10^{-9}$, every $\cU$
satisfies $\big||S\cap\cU|/N-\sigma|\cU|/N\big|\le5\epsilon_0+4.1\cdot
10^{-15}+10^3/\sqrt q<0.00006$.
\end{proof}

\subsection{Choosing the coloring and splitting the zeros}\label{sec:choose}
\begin{proof}[Proof of Theorem~\ref{main}]
\emph{The first stage.} By~\eqref{bd}, except with probability less than
$q^{-2}$, every line contains at least $0.3q$ core points, $0.24q$ free
points, $(9/448-0.00005)(q+1)$ reserved points and $q/100$ points of each
initial color $1,\ldots,4$. Indeed each violation requires a deviation of
at least $0.00005(q+1)$ from the mean, and
$7N\exp(-2\cdot0.00005^2(q+1))<q^{-2}$. Counting incidences,
$|\cR|\ge(9/448-0.00005)N$.

Let us check (H3). In a family of fewer than $\lceil0.99q\rceil$ lines every
member has at least $0.01q$ private points, and the private sets of
different members are disjoint. If (H3) fails, there are such a family and
$10^4L$ of its members each with fewer than $0.001q$ private core points.
The union $\cU'$ of their private sets has at least $0.01q\cdot10^4L$
points, of which fewer than $0.1|\cU'|$ are core points, whereas the
expected proportion is $135/448$. By~\eqref{bd} this has probability at
most $\exp(-2(135/448-0.1)^2|\cU'|)\le e^{-8.1qL}$. A family together with
the marked members can be described by a list of $q$ entries from
$2N+1$ possibilities, so there are at most $e^{4q\log q}$ choices, and
(H3) fails with probability less than $q^{-2}$.

\emph{Groups and spanning.} Condition on a first stage as above. The rule of
Section~\ref{rule} satisfies the assumptions of Section~\ref{free}, so by
Lemmas~\ref{groups} and~\ref{span} the group bound in (H1) or the conclusion
of Lemma~\ref{span} fails with probability at most $2q^{-2}$.

\emph{Combining the events.} By Lemma~\ref{spread} and the above, all these
conditions hold except with probability at most $4q^{-2}+10^{-9}$. Call an
outcome of the construction \emph{good} if they hold and moreover
$B<0.449sN$. By~\eqref{collision}, good outcomes have probability greater
than $3.1\cdot10^{-4}-4q^{-2}-10^{-9}$. Fix a good outcome. Then
$|S|\le(\sigma+0.00006)N\le0.41N$ and
\[
 B<0.449sN<0.4713(\sigma-0.00006)N\le0.4713|S| .
\]
A union $\cU$ of $n=\lceil0.99q\rceil$ lines has at least
$n(q+1)-\binom n2\ge0.49994N$ points, so
\[
 |S\cap\cU|\ge(0.49994\sigma-0.00006)N\ge0.4713(\sigma+0.00006)N+0.0115N
 \ge0.4713|S|+0.0115N .
\]
Thus all hypotheses of Proposition~\ref{splitprop} hold.

\emph{Prescribing the remaining bits.} Let $T_*$ be the set given by
Proposition~\ref{splitprop}; $|T_*|=B$. Put independent fair bits on the
reserved points. On every line the expected number of reserved points with
either bit is at least $\frac12(9/448-0.00005)(q+1)>(1/100+0.000019)(q+1)$.
Since $4N\exp(-2\cdot0.000019^2(q+1))<1/2$, more than half of the
assignments of bits to $\cR$ give at least $q/100$ points of each bit on
every line. Extend any such assignment by arbitrary bits on $S\setminus
T_*$. By Section~\ref{outline} there is an assignment on $T_*$ for which
$\widetilde F\ne0$, where the line sums include the reserved points. Give
color $5$ to the points with bit one. Then all lines are distinguished.
The reserved points alone give at least $q/100$ points of color $0$ and of
color $5$ on every line, and the initial colors give the counts for the
colors $1,\ldots,4$.

\emph{Counting.} Distinct prescribed bits give distinct labelled
colorings, so a good outcome yields at least $2^{|S|+|\cR|-B-1}$
six-colorings. As $\sigma+9/448=s$,
\[
 |S|+|\cR|-B-1>\big((1-0.449)s-0.00011\big)N-1>0.236N .
\]
Merging the colors $0$ and $5$ recovers the five-coloring of the outcome,
so different five-colorings give disjoint sets of six-colorings. It
remains to show that good outcomes produce many five-colorings.

Let $\cM$ be the set of points whose final label is a fresh uniform label:
the points that are not free, and the free points at which the label is
redrawn. Each point lies in $\cM$ independently with probability
$\lambda=1-a+a/20=61/80$, and given $\cM$ the labels at the points of $\cM$
are independent and uniform. A point of $\cM$ therefore receives color
$0$ with probability $s$ and any given other color with probability
$1/7$. Put $\varepsilon=10^{-6}$. For a five-coloring $c$ with zero class
$\cC_0$, call $\cM$ \emph{typical for $c$} if
$|\cM\cap\cC_0|\ge(\lambda s-\varepsilon)N$ and
$|\cM\setminus\cC_0|\ge(\lambda(1-s)-\varepsilon)N$. Ignoring the points
outside $\cM$,
\[
 \Prb(\text{the construction produces $c$ and $\cM$ is typical for $c$})
 \le s^{(\lambda s-\varepsilon)N}\,7^{-(\lambda(1-s)-\varepsilon)N}
 <2^{-1.6226N}.
\]
For the coloring produced, $|\cM\cap\cC_0|$ and $|\cM\setminus\cC_0|$ are
binomial with $N$ trials and means $\lambda sN$ and $\lambda(1-s)N$, since
each point independently lies in $\cM$ with a label of the given kind. So
by~\eqref{bd}, $\cM$ fails to be typical for the coloring produced with
probability at most $2e^{-2\varepsilon^2N}$. Good outcomes with typical
$\cM$ therefore have probability greater than $3\cdot10^{-4}$, and they
produce at least $3\cdot10^{-4}\cdot2^{1.6226N}$ distinct five-colorings.
For each of these five-colorings choose one good outcome producing it.
The corresponding sets of extensions are disjoint, so there are at least
$3\cdot10^{-4}\cdot2^{(1.6226+0.236)N}>2^{1.858N}$ six-colorings with the
required properties.
\end{proof}

\section{Concluding remarks}\label{remarks}
Two estimates determine the threshold $10^{50}$. With the constants
used here, the first inequality of~\eqref{budget}, which controls
the stability argument of Section~\ref{split}, holds from about
$q=10^{49.83}$. At about the same order the error bound in the proof of
Lemma~\ref{fourier} suffices for $\E B/(sN)<0.44886$. The other estimates hold
from about $10^{49.2}$ or below. Retuning the constants would therefore
gain little.

A substantial improvement needs two separate gains. The budget depends on
the group-size bound $m$ roughly like $m^6$: with $m=180L$ or $m=90L$ it
would hold from about $10^{47.9}$ or $10^{45.9}$. Lemma~\ref{groups} would
then need a better local bound than Lemma~\ref{atom}, which uses only the
minimum probabilities $3/140$ and $1/140$ of the redraw. The integration
in Section~\ref{collisions} does not depend on $m$. It uses a uniform
bound for the error of Proposition~\ref{cf} throughout a four-dimensional
ball, and the resulting threshold is proportional to the square of its
constant. Even with the largest collision threshold allowed by (H1)
it stays near $10^{48.7}$. An estimate of how
this error decays as $|t|$ grows would remove this obstacle. The present
argument does not decide which planes require a sixth color.

\paragraph{Declaration of use of generative AI and AI-assisted technologies.}
The first part of the proof, including the method of firstly 5-coloring, then identifying 
the collisions, then using the Combinatorial Nullstellensatz, are the ideas of the
author. The second part, the meticulous use of probabilistic arguments, fine-tuning the parameters, as well as
drafting, were heavily assisted by AI tools. The tools used: ChatGPT Astra and Claude Opus 5.5. Finally,
the author reviewed and edited all content and takes full responsibility
for the manuscript.

\appendix
\section{The numerical inequalities}\label{verification}
To check the numerical bounds, run
\begin{center}
\texttt{python3 Six\_colours\_aX\_verify.py}
\end{center}
The program uses rational arithmetic and requires only the standard
library of Python~3.8 or later.
We describe the main calculations and the passage from one endpoint
to all larger orders.

\paragraph{The response coefficient.}
With $\pi_+=3.1416$, $v_-=(1/3+1/162)/(2\pi_+)$ and $c_-^2=1/(18\pi_+^2)$,
the proof of Lemma~\ref{regression} gives
\[
 \gamma_0^2\ge\frac{7\cdot21^2}{36\,\pi_+}\Big(\frac1{32}+\frac54v_-
 +\frac52\Big(v_-^2+c_-^2\Big(\frac12+\frac{49}{864}\Big)\Big)\Big)^2
 >0.5952^2 .
\]
Hence $\beta<0.55/(0.95\cdot0.595)<0.97303$ and
$\varrho=\beta/\sqrt{1-\beta^2}<4.219<4.22$. The entries of
Table~\ref{derivtable} are upper bounds for
$\frac{19}{20}\sqrt6\,4.22^r\sqrt{r!}$, $\frac{19}{20}4.22^r\sqrt{r!}$ and
$\frac{19}{20}6\cdot4.22^r\sqrt{r!}+\sum_k\binom rk\varphi'_k\varphi'_{r-k}$,
where $\varphi'_0=\sqrt6$ and $\varphi'_k$ is the first of these
expressions.

\paragraph{The series.}
For a polynomial $T(x)=\sum t_nx^n$ put $I(T)=\sum t_n18^{n+2}/(n+2)$, the
integral of $xT(x)$ over $[0,18]$. Let $z$ be the polynomial of
Section~\ref{collisions}. Start with $T=1$ and, for $h=80,79,\ldots,1$,
replace $T$ by $1-(x+z)T/h$; this gives the Taylor polynomial of degree $80$
of $e^{-y}$ at zero evaluated at $y=x+z$, an upper bound for $y\ge0$.
Start with $\Sigma'=0$ and, for $j=0,\ldots,25$, add $I(T)^2/(j!(j+1)!)$ to
$\Sigma'$ and replace $T$ by $zT$. All products are exact. Then
\[
 (4\pi\nu)^2\delta_Z\le \Sigma'+\frac{2\cdot36^{26}}{26!\,27!}+
 \frac{38}{\sum_{n=0}^{59}18^n/n!},
\]
where $0\le z\le6$ on $[0,18]$ is checked at the critical points of $z$.
The script finds $\Sigma'<0.04333851$ and the right side below $0.0433391$.
With $\pi>3.14159$ this gives $49\delta_Z/(2s^{3/2})<0.448762$.

\paragraph{The number of colorings.}
With $\lambda=61/80$ and $\varepsilon=10^{-6}$, the exponent
$\lambda s\log_2(1/s)+\lambda(1-s)\log_27-\varepsilon\log_2(7/s)$ exceeds
$1.6226$. The script checks this with rational bounds for $\log2$,
$\log(7/3)$ and $\log7$ obtained from the series of
$2\operatorname{artanh}$.

\paragraph{Dependence on the order.}
Put $x=\log q$. In the group estimate use $m\ge360\cdot116$ and
$0.9^m\le q^{-36}$. For growing numerators substitute $1+x$ for $L$.
Cancel the factor $m$ in $(d_*+1)k_*/(500mq)$ first. The resulting
numerators are sums of nonnegative multiples of $x^u(1+x)^v$ with
$u+v\le8$. After division by $q$ or $\sqrt q$ the bounds decrease
by~\eqref{monotone}. For $m/x$ use $360(1+1/x)$.
To check the exponential bounds after summing over unions of lines,
divide the exponents by $q\log q$ and use that $q/\log q$ increases.
All entries of Table~\ref{qtable} are rounded upwards.
\begin{table}[htbp]
\centering\small
\begin{tabular}{@{}lll@{}}
\toprule
Quantity & Upper bound for $q\ge10^{50}$ & Required\\
\midrule
$1.0001\,e\,a_1/m$ & $0.879$ & $\le0.9$\\
$5.9\cdot10^{19}(\log q)^2/\sqrt q$ & $0.079$ & $\le1$\\
$n_2/q$ & $8\cdot10^{-28}$ & $\le10^{-5}$\\
$(d_*+1)k_*/(500mq)$ & $0.686$ & $\le1$\\
$(7p_*+2)/q$ & $3.5\cdot10^{-15}$ & $\le3\cdot10^{-4}$\\
$(b_*+p_*+m)/q$ & $5\cdot10^{-16}$ & $\le10^{-5}$\\
$2000m/(2\cdot10^6\log q)$ & $0.364$ & $\le1$\\
$r_*/\sqrt q$ & $7\cdot10^{-8}$ & $\le1$\\
Error on $|t|\le50$ & $6.9\cdot10^{-5}$ & $<7\cdot10^{-5}$\\
\bottomrule
\end{tabular}
\caption{Uniform bounds used in the proof.}\label{qtable}
\end{table}


\par\bigskip
\noindent\begin{minipage}{\linewidth}
\raggedright
  \small ELTE E\"otv\"os Lor\'and University, Institute of Mathematics, Department of Computer Science,\\
  \small P\'azm\'any P\'eter s\'et\'any 1/C, H-1117 Budapest, Hungary\\[2pt]
  \small Department of Mathematics, J. Selye University, 945 01 Komarno, Slovakia;\\[2pt]
  \small\texttt{peter.sziklai@ttk.elte.hu}
\end{minipage}
\end{document}